\documentclass[reqno, 10pt]{amsart}

\usepackage{amsmath}
\usepackage[active]{srcltx}
\usepackage{amssymb}
\usepackage[dvips]{graphicx}
\usepackage{xcolor}
\usepackage{hyperref}
\usepackage[margin=1in]{geometry}

\usepackage{marginnote}

\usepackage{comment}

\numberwithin{equation}{section}
\newtheorem{Theorem}{Theorem}[section]
\newtheorem{Definition}[Theorem]{Definition}
\newtheorem{Lemma}[Theorem]{Lemma}
\newtheorem{Remark}[Theorem]{Remark}

\newtheorem{Corollary}[Theorem]{Corollary}
\usepackage{enumerate}

\begin{document}

\title{strong uniform distribution for multiple ergodic averages}

\author[V. Bergelson]{Vitaly Bergelson}
\address[V.Bergelson]{Department of Mathematics \\ Ohio State University \\ Columbus, OH 43210, USA}
\email{vitaly@math.ohio-state.edu}

\author[Y. Son]{Younghwan Son}
\thanks{ The second author is supported by the Basic Science Research Institute Fund (NRF grant no. RS-2021-NR060139) and by the National Research Foundation of Korea (NRF) grant funded by the Korea government (MSIT) (RS-2025-24523340).}
\address[Y. Son]{Department of Mathematics \\  POSTECH \\  Pohang, 37673, Korea}
\email{yhson@postech.ac.kr}

\maketitle

\begin{abstract}
We obtain new results on almost everywhere convergence of multiple ergodic averages which involve sequences of measurable transformations acting on a topological space $X$, equipped with a Borel probability measure. 
Although almost everywhere convergence results valid for continuous functions do not necessarily extend to measurable functions, our main theorem provides sufficient conditions under which these results do extend to bounded measurable functions and, more generally, to suitable $L^p$ spaces.

In a nutshell, our main theorem provides a method for establishing the strong uniform distribution of multiple ergodic averages by utilizing pointwise ergodic theorems involving ``single" averages in conjunction  with some (classical and/or new) uniform distribution results.

In particular, we obtain applications of our method in the following settings:  
\begin{enumerate} 
\item  translations on nilmanifolds along polynomial sequences and their analogues along polynomials evaluated at primes;
\item piecewise monotone maps on the unit interval, with averages taken along sequences of positive lower density, sequences arising from Hardy fields, and the primes;
\item sequences of transformations $(T_n)_{n \in \mathbb{N}}$ with $T_n x = \theta^n x \, (\bmod \, 1)$, where $\theta>1$ is an algebraic number;
\item multiple averages along certain sequences arising from multiplicative semigroups of $(\mathbb{N}, \times)$.
\end{enumerate} 
\end{abstract}

\renewcommand{\thefootnote}{\fnsymbol{footnote}} 
    \renewcommand{\thefootnote}{\arabic{footnote}} 

\section{Introduction}
The goal of this paper is to obtain new results on almost everywhere convergence of multiple ergodic averages which involve sequences of measurable transformations acting on a topological space $X$, equipped with a Borel probability measure. 

To give the reader a flavor of the results obtained in this paper, we start with formulating some easy to state corollaries of more general theorems, which will be proved in the subsequent sections. 
In the formulations below (and throughout this paper), we use $\lambda$ to denote Lebesgue measure on the relevant spaces (the unit interval $[0,1]$, the real line $\mathbb{R}$, the torus $\mathbb{T}:=\mathbb{R}/\mathbb{Z}$, etc.).

Our first result concerns multiple ergodic averages arising from polynomial translations on the torus, both along the integers and along the primes.
\begin{Theorem}[cf. Theorems \ref{sec2:pointwiseconv-poly:2} and \ref{thm:translation:prime:torus}]
\label{thm1:intro}
For any polynomials $q_1(n), \dots, q_k(n) \in \mathbb{R}[n]$ and for any bounded measurable functions $f_1, \dots, f_k$ on $\mathbb{T}$,  
\begin{equation}
\label{eq1:thm1.1}
\lim_{N \rightarrow \infty} \frac{1}{N} \sum_{n=1}^{N} \prod_{i=1}^k f_i (x +  q_i(n))
\end{equation}
exists for $\lambda$-almost every $x \in \mathbb{T}$. 
Also, if $(p_n)_{n \in \mathbb{N}}$ is the sequence of primes in increasing order, 
\begin{equation}
\label{eq2:thm1.1}
\lim_{N \rightarrow \infty} \frac{1}{N} \sum_{n=1}^{N} \prod_{i=1}^k f_i (x +  q_i( p_n))  
\end{equation}
exists for $\lambda$-almost every $x \in \mathbb{T}$. 

Furthermore, if the polynomials $q_1(n), \dots, q_k(n)$ are $\mathbb{Q}$-independent in the sense that for any non-zero $k$-tuple $(h_1, \dots, h_k) \in \mathbb{Q}^k$, the polynomial $\sum_{i=1}^k h_i q_i(n)$ has at least one irrational coefficient other than the constant term,
then for any bounded measurable functions $f_1, \dots, f_k$ on $\mathbb{T}$, 
\begin{equation}
\label{eq3:thm1.1}
\lim_{N \rightarrow \infty} \frac{1}{N} \sum_{n=1}^{N} \prod_{i=1}^k f_i (x +  q_i(n))  = \prod_{i=1}^k \int f_i \, d \lambda
\end{equation}
for $\lambda$-almost every $x \in \mathbb{T}$, and
\begin{equation}
\label{eq4:thm1.1}
\lim_{N \rightarrow \infty} \frac{1}{N} \sum_{n=1}^{N} \prod_{i=1}^k f_i (x +  q_i( p_n))  = \prod_{i=1}^k \int f_i \, d \lambda
\end{equation}
for $\lambda$-almost every $x \in \mathbb{T}$.
\end{Theorem}

The next result is a special case of a more general theorem dealing with piecewise monotone maps on the unit interval $[0,1]$. Let $T_{b} x = bx \, \bmod \, 1$, ($b \in \mathbb{N}$, $b \geq 2$), $T_{\beta} x = \beta x \, \bmod \, 1$, ($\beta > 1$, $\beta \notin \mathbb{N}$), and let $T_G$ be the Gauss map defined by $T_G(x) = \frac{1}{x} \, \bmod \,1$ for $x \ne 0$, with $T_G(0) =0$.  
It is well-known that $T_{b}$ is $\lambda$-preserving and $T_G$ is $\mu_G$-preserving, where $\mu_G(A) = \frac{1}{\log 2} \int_A \frac{dx}{1+x}$. Also, by a theorem of R{\'e}nyi (\cite{Ren}), there exists a unique $T_{\beta}$-ergodic probability measure $\mu_{\beta}$, which satisfies $1 - 1/\beta \leq \frac{d \mu_{\beta}}{d \lambda} \leq \frac{1}{1- 1/\beta}$.
\begin{Theorem}
\label{Thm1.2}
Let $(m_n)_{n \in \mathbb{N}}$ be an increasing sequence of positive integers such that one of the following conditions holds:
\begin{enumerate}
\item (cf. Theorem \ref{jointergodicity:conzetype}) the lower density of the set $\{ m_n: n \in \mathbb{N}\}$ is positive:
$$\underline{d} (\{ m_n: n \in \mathbb{N}\}) := \liminf\limits_{N \rightarrow \infty} \frac{|\{m_n:n \in \mathbb{N} \} \cap \{1 , 2, \dots, N\} |}{N} > 0,$$ 
\item (cf. Theorem \ref{sec4.4:Cor:main}) $(m_n)_{n \in \mathbb{N}}$ is the sequence of primes in increasing order,
\item (cf. Theorem \ref{thm:pm4.3:4.21}) $m_n = [n^c]$ for some $c \geq 1$.
\end{enumerate}

Then, under the assumption that $\log \beta \ne \frac{\pi^2}{6 \log 2}$, for any bounded measurable functions $f_1, f_2, f_3$ on $[0,1]$,
\begin{equation}
\label{eq:thm1.2}
\lim_{N \rightarrow \infty} \frac{1}{N} \sum_{n=1}^N f_1 (T_b^{m_n} x) \, f_2 (T_{\beta}^{m_n} x)  \, f_3 (T_G^{m_n} x) = \int f_1 \, d \lambda \, \int f_2 \, d \mu_{\beta} \, \int f_3 \, d \mu_G
\end{equation} 
for $\lambda$-almost every $x \in [0,1]$.
\end{Theorem}
\begin{Remark}
The condition $\log \beta \ne \frac{\pi^2}{6 \log 2}$ guarantees that the three transformations appearing in formula \eqref{eq:thm1.2} have distinct entropy values.
It is an open question whether Theorem \ref{Thm1.2} remains valid without this assumption.
\end{Remark}

Our next result concerns multiple ergodic averages associated with exponential sequences of algebraic numbers.
\begin{Theorem}[cf. Theorem \ref{Thm:Bourgain:algebraic:multiple}]
\label{thm3:intro}
Let $\theta_1, \dots, \theta_k$ be distinct algebraic numbers such that  $\theta_i > 1$ for all $i = 1, 2, \dots, k$.  
Then, for any $1$-periodic bounded measurable functions $f_1, \dots, f_k$ on $\mathbb{R}$,
\begin{equation} 
\label{eq:thm1.3}
\lim_{N \rightarrow \infty} \frac{1}{N} \sum_{n=1}^N \prod_{i=1}^k  f_i ( \theta_i^{n} x) = \prod_{i=1}^k \int_0^1 f_i \, d \lambda 
\end{equation}
for $\lambda$-almost every $x \in \mathbb{R}$.
\end{Theorem}

We next consider multiple averages associated with multiplicative semigroups.
Following Marstrand (\cite{Mar}), we call an increasing sequence $(s_n)_{n \in \mathbb{N}}$ a $\mathcal{M}^*$ sequence if for any $1$-periodic bounded measurable function $f$ on $\mathbb{R}$, the averages
\begin{equation}
\frac{1}{N} \sum_{n=1}^N f(s_n x) 
\end{equation}
converge for $\lambda$-almost every $x \in [0,1]$. In this case, the limit is necessarily $\int_0^1 f \, d \lambda$ (see Remark \ref{rem:Raikov}).

Let $b_1, b_2, \dots, b_k$ be integers such that $b_i \geq 2$ for all $i = 1, 2, \dots, k$ and $(b_i, b_j) =1$ for $i \ne j$.
For each $i = 1, 2, \dots, k$, the sequence $(s_n^{(i)})_{n \in \mathbb{N}}$ is the enumeration of $\{b_1^{m_1} \cdots b_i^{m_i}: m_1, \dots, m_i \in \mathbb{N} \cup \{0\} \}$ in increasing order. 
Marstrand (\cite{Mar}) showed that each $(s_n^{(i)})_{n \in \mathbb{N}}$ is a $\mathcal{M}^*$ sequence. 
Thus, for every $1$-periodic bounded measurable function $f$ on $\mathbb{R}$, 
\begin{equation}
\label{eq1.8:int}
\lim_{N \rightarrow \infty} \frac{1}{N} \sum_{n=1}^N f(s_n^{(i)} x) = \int_0^1 f \, d \lambda
\end{equation}
for $\lambda$-almost every $x \in [0,1]$. 

The following result is an extension of \eqref{eq1.8:int} to multiple ergodic averages. 
\begin{Theorem}[Corollary \ref{cor:intro:cite:M*}]
\label{thm4:intro}
For any $1$-periodic bounded measurable functions $f_1, \dots, f_k$ on $\mathbb{R}$, 
\begin{equation}
\label{eq:thm1.4}
\lim_{N \rightarrow \infty} \frac{1}{N} \sum_{n=1}^N \prod_{i=1}^k f_i(s_n^{(i)} x) = \prod_{i=1}^k \int_0^1 f_i \, d \lambda
\end{equation}
for $\lambda$-almost every $x \in [0,1]$.
\end{Theorem}
Theorem \ref{thm4:intro}, in turn, is a special case of the following more general result, which will be proved in Section \ref{sec:marstrand}. 
\begin{Theorem}[Theorem \ref{Thm:Mar:multi}]
\label{thm:mar:int}
Let $(a_n^{(i)})_{n \in \mathbb{N}}$ be a $\mathcal{M}^*$ sequence for $1 \leq i \leq k$. 
Suppose that for almost every $x$, $(a_n^{(1)}x, \dots, a_n^{(k)} x)_{n \in \mathbb{N}}$ is uniformly distributed in $\mathbb{T}^k$. 
Then for any $1$-periodic bounded measurable functions $f_1, \dots, f_k$,
\[ \lim_{N \rightarrow \infty} \frac{1}{N} \sum_{n=1}^N \prod_{i=1}^k f_i (a_n^{(i)} x) = \prod_{i=1}^k \int f_i \, d \lambda \]
for $\lambda$-almost every $x$.
\end{Theorem}
 To illustrate the versatility of Theorem \ref{thm:mar:int}, let $(a_n)_{n \in \mathbb{N}}$ be the increasing enumeration of $\{ 2^l 3^m: l, m \in \mathbb{N} \}$ and let $(b_n)_{n \in \mathbb{N}}$ be the increasing enumeration of $\{ 5^{p} 7^{q}: p, q \in \mathcal{P} \}$.
Then one can show (see Remark \ref{rmk:pair:intro}) that $(a_n x, b_n x)_{n\in\mathbb N}$ is uniformly distributed in $\mathbb{T}^2$ for $\lambda$-almost every $x$. Therefore, Theorem \ref{thm:mar:int} implies the following result.
\begin{Corollary}
\label{cor:ud:rem6.9} 
let $(a_n)_{n \in \mathbb{N}}$ be the increasing enumeration of $\{ 2^l 3^m: l, m \in \mathbb{N} \}$ and let $(b_n)_{n \in \mathbb{N}}$ be the increasing enumeration of $\{ 5^{p} 7^{q}: p, q \in \mathcal{P} \}$.
Then, for any $1$-periodic bounded measurable functions $f_1, f_2$ on $\mathbb R$,
\begin{equation} 
\label{eq:ud:rem6.9} 
\lim_{N\to\infty}\frac1N\sum_{n=1}^N f_1(a_nx)f_2(b_nx) = \int_0^1 f_1 \,d\lambda \int_0^1 f_2 \,d\lambda
\end{equation}
for $\lambda$-almost every $x$.
\end{Corollary}

If one assumes that the functions $f_i$ appearing in the formulation of Theorems \ref{thm1:intro} - \ref{thm4:intro} are continuous, then the formulas \eqref{eq1:thm1.1}, \eqref{eq2:thm1.1}, \eqref{eq3:thm1.1}, \eqref{eq4:thm1.1}, \eqref{eq:thm1.2}, \eqref{eq:thm1.3}, \eqref{eq:thm1.4} can be obtained by the methods of the theory of uniform distribution. 
So, one can say the results formulated above, as well as the additional results contained in this paper, establish the phenomenon of {\em strong uniform distribution} for multiple ergodic averages in the same sense as referred to in papers by Khintchine (\cite{Khi}) and Marstrand (\cite{Mar}).

The essence of the method for establishing strong uniform distribution results, that we introduce and utilize in this paper, is summarized in a simplified form in the following theorem. 

\begin{Theorem}
\label{ThmA}
Let $(X, \mathcal{B}, \mu)$ be a probability space, where $X$ is a compact metric space, $\mathcal{B}$ is the Borel $\sigma$-algebra of $X$ and $\mu$ is a probability measure on $(X, \mathcal{B})$. 
Let $m \in \mathbb{N}$, and for $i = 1, 2, \dots, m$, let $(S_n^{(i)})_{n \in \mathbb{N}}$ be a sequence of measurable transformations on $(X, \mathcal{B})$.
Suppose that for each $i = 1, 2, \dots, m$, there exists a probability measure $\nu_i$ on $(X, \mathcal{B})$, which is equivalent to $\mu$, (that is, every $\mu$-null set is $\nu_i$-null and vice versa) such that for any bounded measurable function $f$ on $X$, the limit
\begin{equation*}
\lim_{N \rightarrow \infty} \frac{1}{N} \sum_{n=1}^N f(S_n^{(i)} x) = \int f \, d \nu_i
\end{equation*}
exists for $\mu$-almost every $x$.
Assume further that for any continuous functions $g_1, \dots, g_m$, the averages
\begin{equation*}
    \label{eq1.1} A_N (g_1, \dots, g_m) (x) = \frac{1}{N} \sum_{n=1}^N \prod_{i=1}^m g_i (S_n^{(i)} x) 
\end{equation*}    
converge for $\mu$-almost every $x$. 

Then for any bounded measurable functions $f_1, \dots, f_m$, the averages
\begin{equation}
\label{eq:intro:1.12}
    A_N (f_1, \dots, f_m) (x) = \frac{1}{N} \sum_{n=1}^N \prod_{i=1}^m f_i (S_n^{(i)} x) 
\end{equation}
converge for $\mu$-almost every $x$.
\end{Theorem}

Briefly put, Theorem \ref{ThmA} and its more general version, Theorem \ref{main:thm:sec1} which is proved in Section \ref{sec:intro}, provide a method for establishing   the strong uniform distribution of multiple ergodic averages by utilizing pointwise ergodic theorems involving ``single" averages in conjunction  with some (classical and/or new) uniform distribution results.
 Theorem \(\ref{main:thm:sec1}\) also allows some of the functions in \eqref{eq:intro:1.12} to belong to suitable $L^p$ spaces rather than $L^\infty$.
We would like to stress that in order to obtain various applications of Theorem \ref{ThmA} and Theorem \ref{main:thm:sec1}, we utilize highly non-trivial pointwise ergodic theorems established in  \cite{BKQW}, \cite{BW}, \cite{Bou1}, \cite{Bou2}, \cite{Bou3}, \cite{Con}, \cite{Mar}, \cite{MeSl}, \cite{MiTr}.

The structure of the paper is as follows: 
In Section \ref{sec:intro}, we prove Theorem \ref{main:thm:sec1}, of which Theorem \ref{ThmA} is a special case.
In Section \ref{sec:translation} we discuss translation actions on a nilmanifold. 
In Section \ref{piecewisemap}, we extend the results on the joint ergodicity of piecewise monotone maps, which were obtained in \cite{BerSon}. 
In Sections \ref{sec:beta} and \ref{sec:marstrand} we present additional applications of Theorem \ref{ThmA} to sequences of transformations $T_n x = \theta^n x$, where $\theta$ is an algebraic number, and  $T_n x = a_n x$, where $(a_n)_{n \in \mathbb{N}}$ is an $\mathcal{M}^*$ sequence, respectively.

\section*{AI Declaration}
OpenAI's ChatGPT (GPT-5.6 Sol Pro) was used mainly for language editing during the preparation of this manuscript. Also, a communication with AI helped the authors formulate Remark \ref{rem:Schanuel}.

\section{Main results}
\label{sec:intro}
In this section, $(X, \mathcal{B}, \mu)$ denotes a probability space, where $X$ is a compact metric space,  $\mathcal{B}$ is the Borel $\sigma$-algebra of $X$, and $\mu$ is a probability measure on $(X, \mathcal{B})$.
Let $k \in \mathbb{N}$, and for each $i = 1, 2, \dots, k$, let $(S_n^{(i)})_{n \in \mathbb{N}}$ be a sequence of measurable transformations on $(X, \mathcal{B})$.
Given bounded measurable functions $f_1, \dots, f_k$ on $X$, consider the multiple ergodic averages: 
\begin{equation}
\label{eq2.1}
A_N (f_1, \dots, f_k) (x) = \frac{1}{N} \sum_{n=1}^N \prod_{i=1}^k f_i (S_n^{(i)} x).
\end{equation}

Our goal is to show that under certain natural conditions on the sequences $(S_n^{(i)})_{n \in \mathbb{N}}$, $i = 1, 2, \dots,k$, almost everywhere convergence of the averages \eqref{eq2.1} for continuous functions $f_1, \dots, f_k$ implies almost everywhere convergence for bounded measurable functions. 

Before embarking on this task, we list two well-known examples which demonstrate that even in the case $k=1$ almost everywhere convergence of the averages
\begin{equation}
\label{eq2.2}
 A_N (f) (x) = \frac{1}{N} \sum_{n=1}^N   f ( S_n x) 
\end{equation}
for all $f \in C(X)$ does not guarantee almost everywhere convergence for all $f \in L^{\infty}(X, \mathcal{B}, \mu)$.
\begin{enumerate}
\item Consider the sequence of transformations  $S_n: [0,1] \rightarrow [0,1]$ defined by $S_n x = nx  \bmod \, 1$. 
Since for any irrational $x$, the sequence $(nx)_{n \in \mathbb{N}}$ is uniformly distributed $\bmod \, 1$, we have that  for any $f \in C([0,1])$ and any $x \notin \mathbb{Q}$,
\begin{equation}
\label{eq2.3}
 \lim_{N \rightarrow \infty} \frac{1}{N} \sum_{n=1}^N   f ( S_n x)  = \int_0^1 f \, d \lambda.
\end{equation}
Khintchine (\cite{Khi}) conjectured that formula \eqref{eq2.3} holds almost everywhere for any bounded measurable function $f$. 
However, Marstrand (\cite{Mar}) disproved this by showing that
 for any $\epsilon > 0$, there exists a measurable set $B$ with $\lambda (B) < \epsilon$ such that 
\[ \limsup_{N \rightarrow \infty} \frac{1}{N} \sum_{n=1}^N 1_B (S_n x) = 1 \, \text { for  all } x. \]
Moreover, it is known (\cite[Proposition 3.7]{JunRos}) that for a typical set $B$, 
\[ \limsup_{N \rightarrow \infty} \frac{1}{N} \sum_{n=1}^N 1_B (S_n x) = 1 \, \text{ a.e. }
\text{ and }  \liminf_{N \rightarrow \infty} \frac{1}{N} \sum_{n=1}^N 1_B (S_n x) = 0 \, \text{ a.e. }\] 
Here ``typical'' is understood in the sense of Baire category: the property holds for a dense $G_\delta$ subset of the space of equivalence classes of measurable sets modulo null sets, endowed with the metric
\[ d([A],[B])=\lambda(A\triangle B), \]
where $[A]$ denotes the equivalence class of $A$ under equality modulo null sets.

\item Let $\alpha \in \mathbb{Q} \setminus \mathbb{Z}$ with $\alpha >0$. 
Consider  a sequence of transformations  $S_n: [0,1] \rightarrow [0,1]$  given by $S_n x = x + n^{\alpha} \, (\bmod \, 1)$. 
While $(S_n x)_{n \in \mathbb{N}}$ is uniformly distributed $\bmod \, 1$ for all $x$,  it was shown in \cite{BerBosBou} that the averages \eqref{eq2.2} fail to converge almost everywhere for some bounded measurable functions on $[0,1]$.
Recently, Mondal (\cite{Mo}) strengthened this result by proving that for any $\epsilon > 0$, there exists a measurable set $B$ with $\lambda (B) < \epsilon$ such that 
\[ \limsup_{N \rightarrow \infty} \frac{1}{N} \sum_{n=1}^N 1_B (S_n x) = 1 \, \text{ a.e.}
\text{ and } \,  \liminf_{N \rightarrow \infty} \frac{1}{N} \sum_{n=1}^N 1_B (S_n x) = 0 \, \text{ a.e. }\] 
\end{enumerate}

We now recall the Banach principle, which plays a central role in the proof of our main result, Theorem \ref{main:thm:sec1}.
A linear operator $V$ on $L^r(X, \mathcal{B}, \mu)$ is said to be {\em measure continuous} (or {\em continuous in measure}) if for $f_n, f \in L^r(X, \mathcal{B}, \mu)$ with $\| f_n - f \|_r \rightarrow 0$ as $n \rightarrow \infty$,  $\mu \{x: |V f_n (x) - V f (x) | > \epsilon \} \rightarrow 0$ as $n \rightarrow \infty$ for any $\epsilon > 0$.
\begin{Theorem} [cf. \cite{Ga}, Chapter 1]
\label{thm:BanachPrinciple}
Let $r \geq 1$.  
Let $(U_n)_{ n \in \mathbb{N}}$ be a sequence of linear operators on $L^r(X, \mathcal{B}, \mu)$, each of which is measure continuous.
Let $U f(x) = \sup_{n \geq 1} |U_n f(x)|.$ 
Suppose that $U f(x) < \infty$ almost everywhere for all $f \in L^r (X, \mathcal{B}, \mu)$. 
Then there exists a positive decreasing function $C(\alpha)$ defined for $\alpha > 0$ tending to zero as $\alpha \rightarrow \infty$ such that for all $f \in L^r (X, \mathcal{B}, \mu)$ and for all $\alpha >0$
\begin{equation} 
\label{sec1:eq:BanachPrinciple:condi}
\mu (\{ x: U f(x) > \alpha \|f \|_r \}) \leq C (\alpha).
\end{equation}
Moreover, if the sequence $(U_n)_{n \in \mathbb{N}}$  satisfies the inequality \eqref{sec1:eq:BanachPrinciple:condi}, then the set of $f \in L^r$ for which $U_n f(x)$ is almost everywhere convergent is a closed subspace in $L^r$. 
\end{Theorem}

Before presenting our main theorem, we need to introduce some pertinent notions.
Let $(S_n)_{n \in \mathbb{N}}$ be a sequence of measurable transformations on $(X, \mathcal{B})$.
We say that the sequence $(S_n)_{n \in \mathbb{N}}$ is 
\begin{enumerate}
\item {\em pointwise good} in $L^{r} (X, \mathcal{B}, \mu)$ (for some $r \in [1, \infty)$) if
\begin{itemize}
\item for each $n \in \mathbb{N}$, the associated map $f \mapsto f \circ S_n$ defines a linear operator on $L^r(\mu)$ that is measure continuous on $L^r(\mu)$,
\item for every $f \in L^{r} (\mu)$, the averages $\frac{1}{N} \sum\limits_{n=1}^N f (S_n x)$ converge for $\mu$-almost every $x$,
\end{itemize}
\item {\em pointwise ergodic} in $L^{\infty} (X , \mathcal{B}, \mu)$ with respect to $\nu$ if $\nu$  is  a probability measure on $(X, \mathcal{B})$ equivalent to $\mu$ such that for any $f \in L^{\infty}(\mu)$, 
\begin{equation}
\label{eq:a.e.conv:infty}
\lim_{N \rightarrow \infty} \frac{1}{N} \sum_{n=1}^N f (S_n x) = \int f \, d \nu
\end{equation}
for $\mu$-almost every $x$.
\end{enumerate}

It is worth mentioning that there exists a sequence $(S_n)_{n \in \mathbb{N}}$ which is pointwise ergodic in $L^{\infty}$, even though it is not pointwise good in any $L^{r}$ with finite $r$.
Indeed, Reinhold-Larsson showed in \cite{Rei} that there exists an increasing sequence of positive integers $(m_n)_{n \in \mathbb{N}}$ such that
\begin{itemize}
\item for every $r \in [1,\infty)$ and every aperiodic, ergodic measure-preserving system $(X,\mathcal{B},\mu,T)$, the averages 
\[
\frac{1}{N}\sum_{n=1}^{N} f(T^{m_n}x)
\]
fail to converge almost everywhere for some $f \in L^{r}(\mu)$;
\item for every aperiodic, ergodic measure-preserving system $(X,\mathcal{B},\mu,T)$ and every $f \in L^{\infty}(\mu)$,
\[
\lim_{N\to\infty}\frac{1}{N}\sum_{n=1}^{N} f(T^{m_n}x)
\]
exists for almost every $x$.
\end{itemize}
Assume now that $(X, \mathcal{B}, \mu, T)$ is a strongly mixing system and let $S_n = T^{m_n}, n \in \mathbb{N}$. 
Then, the Blum-Hanson theorem (\cite{BlHa}) implies
\[
\lim_{N\to\infty}\frac{1}{N}\sum_{n=1}^{N} f(S_n x)
= \int f\,d\mu \quad\text{in } L^{2},
\]
for every $f \in L^{2}(\mu)$. 
It then follows from the Reinhold-Larsson theorem that for the special sequence $S_n = T^{m_n}, n \in \mathbb{N},$ for all $f \in L^{\infty}(\mu)$,
\[
\lim_{N\to\infty}\frac{1}{N}\sum_{n=1}^{N} f(S_n x)
= \int f\,d\mu \quad\text{for almost every }x.\]
Thus, $(S_n)_{n \in \mathbb N}$ is pointwise ergodic in $L^{\infty}$ with respect to $\mu$, but is not pointwise good in $L^r$ for any $1\leq r<\infty$.

Here is now the main theorem of this paper.
\begin{Theorem}
\label{main:thm:sec1}
Let $(X, \mathcal{B}, \mu)$ be a probability space, where $X$ is a compact metric space, $\mathcal{B}$ is the Borel $\sigma$-algebra of $X$ and $\mu$ is a probability measure on $(X, \mathcal{B})$.
Let $r \in [1, \infty)$.
Let $(S_n^{(1)})_{n \in \mathbb{N}}, \dots, (S_n^{(\ell)})_{n \in \mathbb{N}}$ and $(T_n^{(1)})_{n \in \mathbb{N}}, \dots, (T_n^{(m)})_{n \in \mathbb{N}} $ be sequences of measurable transformations on $(X, \mathcal{B})$. 
Assume that
\begin{enumerate}
\item  each $(S_n^{(i)})_{n \in \mathbb{N}}$ is pointwise good in $L^{r} (X, \mathcal{B}, \mu)$ for  $i \in \{1, 2, \dots, \ell\}$,
\item each $(T_n^{(j)})_{n \in \mathbb{N}}$ is  pointwise ergodic in $L^{\infty} (X , \mathcal{B}, \mu)$ with respect to $\nu_j$ for $j \in \{1, 2, \dots, m \}$, 
\item for any continuous functions $g_1, \dots, g_{\ell+m}$, the averages
\begin{equation}
\label{eq:a.e.conv:cont}
 \frac{1}{N} \sum_{n=1}^N \prod_{i=1}^{\ell} g_i (S_n^{(i)} x) \prod_{j=1}^m  g_{\ell+j}  (T_n^{(j)} x) 
\end{equation}
converge for $\mu$-almost every $x$.
\end{enumerate}
Let $r_1, \dots, r_{\ell} \geq r$ with $\sum\limits_{i=1}^{\ell} \frac{1}{r_i} \leq \frac{1}{r}$. Then for any $f_1, f_2, \dots, f_{\ell+m}$ with $f_i \in L^{r_i} (\mu)$ for $i \leq \ell$ and $f_i \in L^{\infty} (\mu)$ for $i \geq \ell+1$,  the averages
\begin{equation}
\label{eq:first:conv:thm}
 A_N (f_1, \dots, f_{\ell+m}) (x) = \frac{1}{N} \sum_{n=1}^N  \prod_{i=1}^{\ell} f_i (S_n^{(i)} x) \prod_{j=1}^m  f_{\ell+j}  (T_n^{(j)} x) 
 \end{equation}
converge for $\mu$-almost every $x$.

 Assume in addition that there exist Borel probability measures $\mu_1, \dots, \mu_{\ell}$ on $(X, \mathcal{B})$ such that for some $C \geq 1$, $\frac{1}{C} \mu \leq \mu_i \leq C \mu$ for $1 \leq i \leq \ell$ and  for $\mu$-almost every $x$, the sequence $(S_n^{(1)} x, \dots, S_n^{(\ell)} x, T_n^{(1)} x, \dots, T_n^{(m)} x)_{n \in \mathbb{N}}$ is equidistributed with respect to $\mu_1 \times \cdots \times \mu_{\ell} \times \nu_1 \times \cdots \times \nu_m$, equivalently, for any continuous $g_1, \dots, g_{\ell+m}$ on $X$,  
\begin{equation}
\label{thm:equiv.conv2}
\lim_{N \rightarrow \infty} \frac{1}{N} \sum_{n=1}^{N}  \prod_{i=1}^{\ell} g_i (S_n^{(i)} x) \prod_{j=1}^m  g_{\ell+j}  (T_n^{(j)} x)  = \prod_{i=1}^{\ell} \int g_i \, d \mu_i  \prod_{j=1}^{m} \int g_{\ell+j} \, d \nu_j.
\end{equation}
Then, for any $f_1, f_2, \dots, f_{\ell+m}$ with $f_i \in L^{r_i} (\mu)$ for $i \leq \ell$ and $f_i \in L^{\infty} (\mu)$ for $i \geq \ell+1$, 
\begin{equation}
\label{rem1:eq} 
\lim_{N \rightarrow \infty}\frac{1}{N} \sum_{n=1}^N  \prod_{i=1}^{\ell} f_i (S_n^{(i)} x) \prod_{j=1}^m  f_{\ell+j}  (T_n^{(j)} x)  = \prod_{i=1}^{\ell} \int f_i \, d \mu_i \prod_{j=1}^m \int f_{\ell+j} \, d \nu_j
\end{equation}
for $\mu$-almost every $x$.
\end{Theorem}

The following remarks clarify various aspects of Theorem \ref{main:thm:sec1}.
\begin{Remark}
\begin{enumerate}
\item Theorem \ref{ThmA} may be regarded as the special case of Theorem \ref{main:thm:sec1}, where the $S$-terms are absent (or, equivalently, where the corresponding functions $f_i, 1 \leq i \leq \ell$, are identically $1$).
\item Note that $L^{r_i} (\mu) = L^{r_i} (\mu_i)$ for $i=1, 2, \dots, \ell$, since we assume that $\frac{1}{C} \mu \leq \mu_i \leq C \mu$. 
Moreover, $L^{\infty} (\mu) = L^{\infty} (\nu_j)$ for $j=1, \dots, m$, since the measures $\mu$ and $\nu_j$ are equivalent.
\end{enumerate}
\end{Remark}

\begin{Remark}
\label{rem2.4:var:main}
If condition (1) in Theorem \ref{main:thm:sec1} is replaced with the assumption 
that for each $i=1, 2, \dots, \ell$, the sequence $(S_n^{(i)})_{n \in \mathbb{N}}$ is pointwise good in $L^{q}(\mu)$ for every $q > r$, then the conclusions of Theorem \ref{main:thm:sec1} remain valid for $r_1, \dots, r_{\ell} > r$ satisfying $\sum\limits_{i=1}^{\ell} \frac{1}{r_i} < \frac{1}{r}$.
This variant of Theorem \ref{main:thm:sec1} will be utilized in the derivation of Theorem \ref{thm2.17} below.
\end{Remark}

\begin{proof}[Proof of Theorem \ref{main:thm:sec1}]
Throughout this proof, unless otherwise specified, $\| \cdot \|_{p}$ denotes the $L^p$-norm with respect to $\mu$.
Let $f_1, \dots, f_{\ell+m}$ be measurable functions satisfying $$f_i \in L^{r_i} (\mu) \, (i \leq \ell) \, \text{ and } \, f_i \in L^{\infty} (\mu) \, (i \geq \ell+1).$$
To establish the almost everywhere convergence of the averages $A_N (f_1, \dots, f_{\ell+m}) (x)$, it suffices, by the Cauchy criterion, to show that for any $\epsilon > 0$, 
\begin{equation}
\mu \bigl\{ x: \limsup_{N_1, N_2 \rightarrow \infty} \big| A_{N_2} (f_1, \dots, f_{\ell+m}) (x) - A_{N_1} (f_1, \dots, f_{\ell+m}) (x) \big| > 2 (\ell+m) \epsilon \bigr\} < \epsilon.
\end{equation}

Before proving this, we introduce the following notation: for $i = 1, 2, \dots, \ell$ and $ f \in L^{r} (\mu)$, define
\[ A_N^{(i)} f(x) :=   \frac{1}{N} \sum_{n=1}^N f(S_n^{(i)} x) \]
and the corresponding maximal operator
\[ U^{(i)} f(x) := \sup_{N \geq 1} |A_N^{(i)} f(x)| = \sup_{N \geq 1} \left| \frac{1}{N} \sum_{n=1}^N f(S_n^{(i)} x) \right|.\]

Applying the Banach principle to the sequence $(A_N^{(i)})_{N \in \mathbb{N}}$ for each $1 \leq i \leq \ell$, we obtain a positive decreasing function $C(\alpha)$, defined for $\alpha >0$ and satisfying $C(\alpha) \rightarrow 0$ as $\alpha \rightarrow \infty$, such that for each $i \leq \ell$ and for any $f \in L^r(\mu)$,
\begin{equation}
\label{eq:Banach:C}
\mu \{x: U^{(i)} f(x) > \alpha \|f \|_{r}\}  \leq C(\alpha).
\end{equation}
(Indeed, for each $i=1, 2, \dots, \ell$, by the Banach principle there exists $C_i(\alpha)$ satisfying \eqref{eq:Banach:C}; we may then take $C(\alpha) = \sum_{i=1}^{\ell} C_i(\alpha)$.)

Now fix $0< \epsilon < 1$. We will construct a measurable set $E$ with $\mu (E) < \epsilon$ such that, for every $x \notin E$, 
\begin{equation}
\label{eq:desired}
\limsup_{N_1, N_2 \rightarrow \infty} | A_{N_2} (f_1, \dots, f_{\ell+m}) (x) - A_{N_1} (f_1, \dots, f_{\ell+m})(x) | \leq 2 (\ell+m) \epsilon.
\end{equation}

To construct $E$, fix $\alpha \geq 1$ so that $C(\alpha) < \frac{\epsilon}{3 \ell}$. Then choose $M_1 \geq 1$ sufficiently large so that 
\begin{equation}
\label{eq2.12}
\alpha^{r/r_i} \| f_i\|_{r_i} \leq M_1 -1 \, (i \leq \ell), \quad  \|f_i\|_{\infty} \leq M_1 \, (i \geq \ell+1).
\end{equation}

Next, choose continuous functions $g_1, \dots, g_{\ell}$ on $X$ such that 
\begin{equation}
\label{continuousfn1}
 \alpha^{r/r_i} \| f_i - g_i \|_{r_i} \leq \frac{\epsilon}{M_1^{\ell+m-1}}.
\end{equation}
Choose $M_2 \geq 1$  so that $\| g_i \|_{\infty} \leq M_2$ for $i \leq \ell$. Then choose continuous functions $g_{\ell+1}, \dots, g_{\ell+m}$ on $X$ with
\begin{equation}
\label{constant:M_2}
\| g_{\ell +j} \|_{\infty} \leq \|f_{\ell +j}\|_{\infty} \leq M_1 \quad \text{and} \quad \int |f_{\ell+j} - g_{\ell+j}| \, d \nu_j \leq \frac{\epsilon}{M_1^{m-1} M_2^{\ell}}.
\end{equation}
 
For $1 \leq i \leq \ell$, define 
$$E_i : = \{x:  U^{(i)} |f_i|^{r_i/r} (x) > M_1^{r_i/r}\}$$
$$F_i = \bigl\{x:  U^{(i)} |f_i - g_i|^{r_i/r} (x) >  \left( \frac{\epsilon}{M_1^{\ell+m-1}} \right)^{r_i/r} \bigr\}$$
and 
$$G_i : = \{x:  U^{(i)} |g_i|^{r_i/r} (x) > M_1^{r_i/r}\}.$$ 
Note that by \eqref{eq2.12},
$$M_1^{r_i/r} \geq  (M_1 - 1)^{r_i/r} \geq \alpha \|f_i\|_{r_i}^{r_i/r} = \alpha \left( \int |f_i|^{r_i} \, d \mu \right)^{\frac{1}{r_i} \cdot \frac{r_i}{r}} = \alpha \left( \int \left(|f_i|^{r_i/r} \right)^r \, d \mu \right)^{1/r}= \alpha \| |f_i|^{r_i/r} \|_r$$
and so  $E_i \subset \{x:  U^{(i)} |f_i|^{r_i/r} (x) > \alpha \| |f_i|^{r_i/r} \|_{r} \}$.
Thus, 
\[ \mu(E_i) \leq  \mu (\{x:  U^{(i)} |f_i|^{r_i/r} (x) > \alpha \| |f_i|^{r_i/r} \|_{r} \}) \leq C(\alpha) \leq \frac{\epsilon}{3 \ell}.  \]
Also, by \eqref{continuousfn1},
\[ \left( \frac{\epsilon}{M_1^{\ell+m-1}} \right)^{r_i/r} \geq \left( \alpha^{r/r_i} \| f_i - g_i\|_{r_i} \right)^{r_i/r} = \alpha \| f_i - g_i \|_{r_i}^{r_i/r} = \alpha \| |f_i - g_i|^{r_i/r} \|_{r} \]
and so $F_i \subset \{x:  U^{(i)} |f_i - g_i|^{r_i/r} (x) > \alpha \| |f_i -g_i|^{r_i/r} \|_{r} \}$,
and thus,
$$\mu(F_i) \leq  \mu (\{x:  U^{(i)} |f_i - g_i|^{r_i/r} (x) > \alpha \| |f_i -g_i|^{r_i/r} \|_{r} \}) \leq C(\alpha) \leq \frac{\epsilon}{3 \ell}.$$ 
In addition, by \eqref{eq2.12} and \eqref{continuousfn1}, 
$$\alpha^{r/r_i} \| g_i \|_{r_i} \leq \alpha^{r/r_i} (\|g_i - f_i \|_{r_i} + \| f_i \|_{r_i} ) \leq   \frac{\epsilon}{M_1^{\ell+m-1}} + (M_1 -1) \leq 1+ (M_1-1)  = M_1,$$  
so $\alpha \| |g_i|^{r_i/r} \|_r \leq M_1^{r_i/r}$.
Then, $G_i  \subset \{x:  U^{(i)} |g_i|^{r_i/r} (x) > \alpha \| |g_i|^{r_i/r} \|_{r} \}$, and consequently 
$$\mu(G_i) \leq \mu (\{x:  U^{(i)} |g_i|^{r_i/r} (x) > \alpha \| |g_i|^{r_i/r} \|_{r} \})  \leq C(\alpha) \leq \frac{\epsilon}{3 \ell}.$$
By the assumptions (1), (2), and (3) of the theorem, choose  a measure zero set $H$ such that, for every $x \notin H$, 
\begin{align*}
&\lim_{N \rightarrow \infty} \frac{1}{N} \sum_{n=1}^N \prod_{i=1}^{\ell} g_i (S_n^{(i)} x) \prod_{j=1}^m  g_{\ell+j}  (T_n^{(j)} x)  \, \text{ exists}, \\
&\lim_{N \rightarrow \infty} \frac{1}{N} \sum_{n=1}^N  |f_i - g_i| (S_n^{(i)} x)  \, \text{ exists for } 1 \leq i \leq \ell, \\ 
&\lim_{N \rightarrow \infty} \frac{1}{N} \sum_{n=1}^N  |f_{\ell +j} - g_{\ell +j}| (T_n^{(j)} x)  = \int |f_{\ell +j} - g_{\ell +j}| \, d \nu_j \, \text{ for } 1 \leq j \leq  m.
\end{align*}
Finally, set $E = \bigcup\limits_{i=1}^{\ell} (E_i \cup F_i \cup G_i) \cup H$. Then, clearly, $\mu(E) < \epsilon$. 

Let us show that  \eqref{eq:desired} holds for every $x \notin E$. For brevity, write $k := \ell+m$.
By the triangle inequality, 
\begin{align}
| A_{N_2} (f_1, \dots, f_k) (x) &- A_{N_1} (f_1, \dots, f_k) (x)| \leq | A_{N_2} (f_1, \dots, f_k)(x) - A_{N_2} (g_1, \dots, g_k)(x)| \notag \\ 
&+ | A_{N_2} (g_1, \dots, g_k)(x) - A_{N_1} (g_1, \dots, g_k)(x)| 
+ | A_{N_1} (g_1, \dots, g_k) (x) - A_{N_1} (f_1, \dots, f_k)(x)| \notag
\end{align}
Since $x \notin E$ implies $x \notin H$, we have 
$$\limsup_{N_1, N_2 \rightarrow \infty} | A_{N_2} (g_1, \dots, g_k) (x) - A_{N_1} (g_1, \dots, g_k) (x)| =0.$$
Thus, it suffices to show that, for every $x \notin E$, 
\begin{equation}
\label{eq:desired2}
\limsup_{N \rightarrow \infty} | A_N (f_1, \dots, f_k) (x) - A_N (g_1, \dots, g_k) (x)| \leq k\epsilon.
\end{equation}
We use the following identity
\begin{equation}
\label{id:sumprod1}
\prod_{i=1}^{k} a_i - \prod_{i=1}^{k} b_i = (a_1 - b_1) b_2 \cdots b_{k} + a_1 (a_2-b_2) b_3 \cdots b_k + \cdots + a_1 \cdots a_{k-1}(a_k - b_k).
\end{equation}
Applying \eqref{id:sumprod1} pointwise to the products appearing in the definition of $A_N$, and then averaging over $n$, we obtain
\begin{equation}
\label{eq:generalinequality}
| A_N (f_1, \dots, f_k) (x) - A_N (g_1, \dots, g_k) (x)| \leq 
\sum_{i=1}^k | A_N (g_1, \cdots, g_{i-1}, g_i -f_i, f_{i+1} \dots, f_k) (x)|
\end{equation}

Now we estimate the terms on the right-hand side of \eqref{eq:generalinequality} separately for $i \leq \ell$ and for $i \geq \ell+1$.  

First, suppose that $1 \leq i \leq \ell$. For $x \notin E$, by the definitions of $E_j, F_j, G_j$, we have
\[ \left(U^{(j)} |g_j|^{r_j/r} (x) \right)^{r/r_j}  \leq M_1, \,\, \left(U^{(j)} |f_j|^{r_j/r} (x) \right)^{r/r_j} \leq M_1, \,\,  \left(U^{(j)} |g_j-f_j|^{r_j/r} (x) \right)^{r/r_j}  \leq \frac{\epsilon}{M_1^{k-1}} \]
for $j \leq \ell$.
Using $\|f_j\|_{\infty} \leq M_1, (j \geq \ell+1),$ and applying H\"older's inequality, we obtain
\begin{align*}
&| A_N (g_1, \cdots, g_{i-1}, g_i -f_i, f_{i+1} \dots, f_k) (x)| \\ 
& \quad \leq \frac{1}{N} \sum_{n=1}^N \prod_{j=1}^{i-1} |g_j| (S_n^{(j)} x) \cdot |g_i - f_i| (S_n^{(i)} x) \prod_{j=i+1}^{\ell} |f_j| (S_n^{(j)} x) \cdot M_1^{k- \ell} \\
& \quad \leq \prod_{j=1}^{i-1} \left( U^{(j)} |g_j|^{r_j/r} (x) \right)^{r/r_j} \cdot  \left( U^{(i)} |g_i-f_i|^{r_i/r} (x) \right)^{r/r_i} \cdot \prod_{j=i+1}^{\ell} \left( U^{(j)} |f_j|^{r_j/r} (x) \right)^{r/r_j} \cdot M_1^{k-\ell} \\
& \quad \leq \left( \prod_{j=1}^{i-1} M_1 \right) \cdot \frac{\epsilon}{M_1^{k-1}} \cdot \left( \prod_{j=i+1}^{\ell} M_1 \right) \cdot M_1^{k- \ell}  = \epsilon. 
\end{align*}
Thus, for $x \notin E$ and for $1 \leq i \leq \ell$,
\begin{equation}
\label{small r}
\limsup\limits_{N \rightarrow \infty} | A_N (g_1, \cdots, g_{i-1}, g_i -f_i, f_{i+1} \dots, f_k) (x)| \leq \epsilon.
\end{equation}

Next, suppose that  $\ell+1 \leq i \leq k$.  We use $\|g_j\|_{\infty} \leq M_2 \, (1 \leq j \leq \ell)$,  $\|g_j\|_{\infty} \leq M_1 \, (\ell+1 \leq j \leq i-1)$  and $\|f_j\|_{\infty} \leq M_1 (i+1 \leq j \leq k)$ to obtain
\[ |A_N (g_1, \cdots, g_{i-1}, g_i -f_i, f_{i+1} \dots, f_k) (x)| \leq M_1^{m-1} M_2^{\ell} A_N (|g_i -f_i|) (x), \]
where, writing $i =\ell+j$, $A_N (|g_i -f_i|) (x) = \frac{1}{N} \sum_{n=1}^N |g_i - f_i| (T_n^{(j)} x)$.
By assumption (2) of Theorem \ref{main:thm:sec1} and \eqref{constant:M_2},
\begin{align}
\label{large r}
\limsup_{N \rightarrow \infty} |A_N (g_1, \cdots, g_{i-1}, g_i -f_i, f_{i+1} \dots, f_k) (x) | 
&\leq M_1^{m-1} M_2^{\ell}  \, \lim_{N \rightarrow \infty} A_N (|g_{\ell +j} -f_{\ell +j}|)(x) \notag \\ 
&= M_1^{m-1} M_2^{\ell}  \int |g_{\ell +j} - f_{\ell +j}| \, d \nu_j \leq \epsilon.
\end{align}
Combining \eqref{eq:generalinequality}, \eqref{small r}, and \eqref{large r}, we obtain  \eqref{eq:desired2}. This proves the first assertion.

We now prove the second assertion. Suppose that there exist Borel probability measures $\mu_1, \dots, \mu_{\ell}$ on $(X, \mathcal{B})$ such that,  for some $C \geq 1$, $\frac{1}{C} \mu \leq \mu_i \leq C \mu$ for $1 \leq i \leq \ell$ and, for $\mu$-almost every $x$, the sequence of $k \,  (:= \ell+m)$-tuples $(S_n^{(1)} x, \dots, S_n^{(\ell)} x, T_n^{(1)} x, \dots, T_{n}^{(m)} x)_{n \in \mathbb{N}}$ is equidistributed with respect to $\mu_1 \times \cdots \times \mu_{\ell} \times \nu_1 \times \cdots \times \nu_m$.

For convenience, define probability measures $\eta_1, \dots, \eta_{k}$ by $\eta_i = \mu_i$ for $i \leq \ell$ and $\eta_i = \nu_{i -\ell}$ for $i \geq \ell+1$.
Let $f_1, \dots, f_k$ be measurable functions such that $f_i \in L^{r_i} (\mu) \, ( i \leq \ell)$ and $f_i \in L^{\infty} (\mu) \, (i \geq \ell+1)$. 
By rescaling the functions if necessary, we may assume that 
\begin{equation} 
\label{eq:cond:f}
\int | f_i | \, d \eta_i \leq 1 \text{ for } i \leq \ell \, \text{  and  } \, \| f_i \|_{\infty} \leq 1 \text{ for } i \geq \ell+1.
\end{equation}
We will complete the proof by showing that for any $\epsilon > 0$ there exists a measurable set $F$ with $\mu(F) < \epsilon$ such that if $x \notin F$, 
\begin{equation}
\label{eq:desired:final} 
\limsup_{N \rightarrow \infty} \left|A_N (f_1, \dots, f_{k})(x) - \prod_{i=1}^k \int f_i \, d \eta_i   \right| \leq 2k \epsilon. 
\end{equation}
For the given $\epsilon$, repeat the preceding construction, choosing continuous functions $g_1, \dots, g_{k}$ satisfying \eqref{continuousfn1} and \eqref{constant:M_2} above  and, in addition, 
\begin{equation}
\label{eq:cond:g}
 \int | f_i - g_i | \, d \eta_i < \epsilon \, \text{ for} \, 1 \leq i \leq k, \,  \int | g_i | \,  d \eta_i \leq 1 \text{ for } i \leq \ell \, \text{ and } \,  \| g_j \|_{\infty} \leq 1 \text{ for } j \geq \ell+1.
\end{equation} 
(Since the space of continuous functions is dense in the relevant $L^r$-spaces, a standard approximation argument allows us to choose $g_1, \dots, g_k$ satisfying these additional conditions.)
Let $E$ be the corresponding exceptional set constructed above. 
Let $\tilde{H}$ be a measure zero set such that, for every $x \notin \tilde{H}$, $$(S_n^{(1)} x, \dots, S_n^{(\ell)} x, T_n^{(1)} x, \dots, T_{n}^{(m)} x)_{n \in \mathbb{N}}$$ is equidistributed with respect to $\mu_1 \times \cdots \times \mu_{\ell} \times \nu_1 \times \cdots \times \nu_m$.
Set $F = E \cup \tilde{H}$. Then $\mu(F) = \mu(E) < \epsilon$.
For $x \notin F$, the triangle inequality gives
\begin{align*}
&\left|A_N (f_1, \dots, f_k)(x) - \prod_{i=1}^k \int f_i d \eta_i \right|  \\
&\quad \leq \left|A_N (f_1, \dots, f_k)(x) - A_N (g_1, \dots, g_k)(x) \right| 
+ \left|A_N (g_1, \dots, g_k)(x) - \prod_{i=1}^k \int g_i d \eta_i \right| + \left|\prod_{i=1}^k \int g_i d \eta_i - \prod_{i=1}^k \int f_i d \eta_i \right|. 
\end{align*}
Then as we obtained \eqref{eq:desired2}, we have that 
\begin{equation*}
\limsup_{N \rightarrow \infty} | A_N (f_1, \dots, f_k) (x) - A_N (g_1, \dots, g_k) (x)| \leq k\epsilon.
\end{equation*} 
Moreover, since $x \notin \tilde{H}$ and $g_1, \dots, g_k$ are continuous, the equidistribution assumption gives
\[ \lim_{N \rightarrow \infty} A_N (g_1, \dots, g_k) (x) = \prod_{i=1}^k \int g_i \, d \eta_i\]
Finally, applying identity \eqref{id:sumprod1}, we obtain 
\begin{equation}
\left|\prod_{i=1}^k \int g_i d \eta_i - \prod_{i=1}^k \int f_i d \eta_i \right| \leq 
\sum_{i=1}^k \prod_{j=1}^{i-1} \int \left| g_j \right| \, d \eta_j  \cdot 
\int \left| g_i - f_i \right|  \, d \eta_i 
\cdot  \prod_{j=i+1}^{k}  \int  \left|  f_j \right| \, d \eta_j <  k \epsilon.
\end{equation}
Therefore, 
\[ \limsup_{N \rightarrow \infty} \left| A_N (f_1, \dots, f_k) (x) - \prod_{i=1}^k \int f_i \, d \eta_i \right| \leq 2k \epsilon.\]
Since this holds for every $0 < \epsilon < 1$ with $\mu(F) < \epsilon$, it follows that 
\[ \lim_{N \rightarrow \infty} A_N (f_1, \dots, f_k) (x) = \prod_{i=1}^k \int f_i \, d \eta_i\]
for $\mu$-almost every $x$. This completes the proof. 
 \end{proof}

\section{Applications involving translations on nilmanifolds}
\label{sec:translation}

In this section, we present applications of our main theorem to translations on nilmanifolds. 
Throughout this section, a nilmanifold is a compact homogeneous space of a nilpotent Lie group. 
More precisely, $X$ is a nilmanifold if $X= G/H$, where $G$ is a nilpotent Lie group and $H$ is a cocompact subgroup of $G$. 
The group $G$ acts on $X$ by left translations: for $a \in G$ and $x = b H \in X$, we define $a \cdot x = ab H$. 
We denote by $\mu_X$ the normalized $G$-invariant Haar measure on $X$.

In Subsection \ref{subsec3.1}, we study multiple ergodic averages along polynomial sequences of translations, while in Subsection \ref{subsec3.2}, we consider the corresponding averages along primes.

\subsection{Polynomial sequences and polynomial ergodic averages}
\label{subsec3.1}
A sequence $(g(n))_{n \in \mathbb{Z}}$ in a nilpotent group $G$ is called a {\it polynomial sequence} if $g(n) = a_1^{q_1(n)} \cdots a_{\ell}^{q_{\ell}(n)}$, where $a_1, \dots, a_{\ell} \in G$ and $q_1(n), \dots, q_{\ell}(n) \in \mathbb{Z}[n]$. We refer to $a_1, \dots, a_{\ell}$ as the {\it generators} of the polynomial sequence $g(n)$.

We start this subsection by establishing the following almost everywhere convergence result for multiple ergodic averages along polynomial sequences of translations on nilmainfolds.

\begin{Theorem}
\label{thm2.17}
Let $X = G/H$ be a nilmanifold. 
For $1 \leq i \leq k$, 
let $$g_i(n) = \prod_{j=1}^{{\ell}_i} a_{ij}^{q_{ij} (n)},$$ 
where $a_{i j} \in G$ and $ q_{ij}(n) \in \mathbb{Z}[n]$ for $1 \leq j \leq \ell_i$. 
Assume that for each $1 \leq i \leq k$, the elements $a_{i 1}, \, a_{i2}, \dots, a_{i, \ell_i}$ generate a nilpotent group of step at most two.
Let $r_1, \dots, r_k$ be real numbers with $r_i > 1$ for all $1 \leq i \leq k$ and satisfying $\sum\limits_{i=1}^k \frac{1}{r_i} < 1$.
Then, for any measurable functions $f_1, \dots, f_k$ on $X$ with $f_i \in L^{r_i} (\mu_X)$ for $1 \leq i \leq k$, the averages
\begin{equation}
\label{eq:nilrotation:poly}
A_N (f_1, \dots, f_k)(x):= \frac{1}{N} \sum_{n=1}^{N} \prod_{i=1}^k f_i (g_i(n) x)
\end{equation}
converge for $\mu_X$-almost every $x$. 
\end{Theorem}

\begin{Remark}
We conjecture that Theorem \ref{thm2.17} remains valid under the weaker assumption that for each $1 \leq i \leq k$, $a_{i 1}, \, a_{i2}, \dots, a_{i \ell_i}$ generate a nilpotent group.  
\end{Remark}

Theorem \ref{thm2.17} follows from Theorem \ref{main:thm:sec1} (in the form stated in Remark \ref{rem2.4:var:main}), with the help of the two important results: the equidistribution theorem due to Leibman (\cite{Lei}) for polynomial orbits on nilmanifolds and the almost everywhere convergence of polynomial ergodic averages due to Ionescu,  Magyar, Mirek, and Szarek (\cite{IMMS}).

We now recall these results. We begin with Leibman's equidistribution theorem.  
\begin{Theorem}[Theorem A in \cite{Lei}]
\label{Lei:polyseq:thm1} 
Let $X = G/\Gamma$ be a nilmanifold and let  $(g(n))_{n \in \mathbb{Z}}$ be a polynomial sequence in $G$.
Then, for any $f \in C(X)$ and any $x \in X$, the limit
\[ \lim_{N \rightarrow \infty} \frac{1}{N} \sum_{n=1}^{N} f(g(n) x) \]
exists.
\end{Theorem} 

We next recall results concerning the almost everywhere convergence of polynomial ergodic averages of the form
\begin{equation} 
\label{eq:poly-ergodic}
\frac{1}{N} \sum_{n=1}^{N} f(T_1^{q_1(n)} \cdots T_{\ell}^{q_{\ell}(n)} x),
\end{equation}
where $T_1, \dots, T_{\ell}$ are measure preserving transformations on a probability space $(X, \mathcal{B}, \mu)$, $q_1(n), \dots, q_{\ell} (n) \in \mathbb{Z}[n]$, and $f \in L^{r}(\mu)$ for some $r > 1$.

The study of almost everywhere convergence for polynomial ergodic averages was initiated by Bourgain (\cite{Bou1}, \cite{Bou2}). We will utilize the following generalization of Bourgain's theorem, which was obtained by Ionescu,  Magyar, Mirek and Szarek.
\begin{Theorem}[\cite{IMMS}]
\label{pointconv:multi:IMNS}
Let $T_1, \dots, T_{\ell}$ be a family of invertible measure preserving transformations on a probability space $(X, \mathcal{B}, \mu)$ that generate a nilpotent group of step at most two. 
Let $q_1(n), \dots, q_{\ell}(n) \in \mathbb{Z}[n]$ be polynomials.  
Then for any $f \in L^{r}(\mu)$ with $r > 1$, the averages
\[ \frac{1}{N} \sum_{n=0}^{N-1} f(T_1^{q_1(n)} \cdots T_{\ell}^{q_{\ell}(n)} x)\]
converge for $\mu$-almost every $x$.
\end{Theorem}

\begin{Remark}\label{rem:$p=1$}
(1) The case of commuting transformations was previously established in \cite{Bou1}, \cite{Bou2}, and \cite{MiTr}.

(2) In \cite{BuMa}, it was shown that the restriction $r >1$ is necessary (see also \cite{LaV}). More precisely, for every non-atomic ergodic measure preserving system $(X, \mathcal{B}, \mu, T)$, there exists $f \in L^1(\mu)$ such that the averages 
\[ \frac{1}{N} \sum_{n=1}^N f \left( T^{n^2} x \right)\]
fail to converge on a set of positive measure.
\end{Remark}


\begin{proof}[Proof of Theorem \ref{thm2.17}]
Applying Theorem \ref{pointconv:multi:IMNS}, we deduce that if $g(n) = a_1^{q_1(n)} \dots a_{\ell}^{q_{\ell}(n)}$ is a polynomial sequence such that $a_1, \dots, a_{\ell}$ generate a nilpotent group of step at most two, then for any $f \in L^{r}(\mu_X)$ with $ r>1$, the averages
\begin{equation} 
\frac{1}{N} \sum_{n=1}^N f ( g(n) x)
\end{equation}
converge for $\mu_X$-almost every $x$. 
Indeed, this follows from the observation that if we define $T_i x = a_i x$ for $1 \leq i \leq \ell$, then $g(n) x = T_1^{q_1(n)} \cdots T_{\ell}^{q_\ell(n)} x$.

Moreover, note that  if $g_1(n), \dots, g_k(n)$ are polynomial sequences in $G$, then the sequence $(g_1(n), \dots, g_k(n))$ can be viewed as a polynomial sequence in $G^k$. 
Consequently, Theorem \ref{Lei:polyseq:thm1} implies that if $f_1, \dots, f_k \in C(X)$, then the averages $A_N (f_1, \dots, f_k)(x)$ in \eqref{eq:nilrotation:poly} converge for every $x \in X$.

Thus, Theorem \ref{thm2.17} follows from Theorem \ref{main:thm:sec1}.
\end{proof}


We now describe an application of Theorem \ref{thm2.17} to polynomial orbits on a torus $X = \mathbb{T}^{m} (= \mathbb{R}^{m}/\mathbb{Z}^{m})$, equipped with the $m$-dimensional Lebesgue measure $\lambda^m$. We write $q(n) \notin \mathbb{Q}[n] + \mathbb{R}$ if a polynomial $q(n) \in \mathbb{R}[n]$ has at least one irrational coefficient other than the constant term. 
Polynomials $q_1(n), \dots, q_m (n) \in \mathbb{R}[n]$ are said to be {\em rationally independent modulo $\mathbb{Q}[n] + \mathbb{R}$} if, for any $(h_1, \dots, h_m) \in \mathbb{Q}^m \setminus \{ (0, \dots, 0)\}$, we have
$$\sum\limits_{i=1}^m h_i q_i (n) \notin \mathbb{Q}[n] + \mathbb{R}.$$ 
Recall that Weyl's classical theorem asserts that if $q(n) \notin \mathbb{Q}[n] + \mathbb{R}$, then the sequence $(q(n))_{ n \in \mathbb{N}}$ is uniformly distributed $\bmod \, 1$.  
Moreover, if $q_1(n), \dots, q_m (n) \in \mathbb{R}[n]$ are rationally independent modulo $\mathbb{Q}[n] + \mathbb{R}$, then the sequence $(q_1(n), \dots, q_m(n))_{n \in \mathbb{N}}$ is uniformly distributed on $(\mathbb{T}^m, \lambda^m)$.  
 The following result is similar spirit to Weyl's theorem, but concerns almost everywhere convergence of multiple polynomial translation averages, which may be viewed as an instance of strong uniform distribution.

\begin{Theorem}
\label{sec2:pointwiseconv-poly:2} 
Let $k, m \in \mathbb{N}$. For each $1 \leq i \leq k$, let $Q_i(n) = (q_{i1}(n), \dots, q_{i m}(n))$, where $ q_{ij}(n) \in \mathbb{R}[n]$ for $1 \leq j \leq m$.
Let $r_1, \dots, r_k > 1$ be real numbers satisfying $\sum_{i=1}^k \frac{1}{r_i} < 1$.  
Then for any measurable functions $f_1, \dots, f_k$ on $\mathbb{T}^{m}$ with $f_i \in L^{r_i}(\lambda^m)$ for $1 \leq i \leq k$,
\begin{equation*}
\lim_{N \rightarrow \infty} \frac{1}{N} \sum_{n=1}^{N} \prod_{i=1}^k f_i (x +  Q_i(n)) 
\end{equation*}
exists for almost every $x \in \mathbb{T}^m$.
Furthermore, if the polynomials $q_{ij}(n) \, (1 \leq i \leq k, 1 \leq j \leq m)$ are rationally independent modulo $\mathbb{Q}[n] + \mathbb{R}$, 
then
\begin{equation*}
\lim_{N \rightarrow \infty} \frac{1}{N} \sum_{n=1}^{N} \prod_{i=1}^k f_i (x +  Q_i(n))  = \prod_{i=1}^k \int f_i \, d \lambda^m
\end{equation*}
for almost every $x \in \mathbb{T}^m$.
\end{Theorem}

We remark that a special case of Theorem \ref{sec2:pointwiseconv-poly:2}, when  $Q_i (n) = \alpha_i n^{d_i}$ with distinct degrees $d_i$, also follows from a rather deep result by Kosz, Mirek, Peluse, Wan and Wright.

\begin{Theorem}[\cite{KMPW}]\label{thm:KMPW}
Let $T_1, \dots, T_k$ be commuting, invertible measure preserving transformations on a probability space $(X, \mathcal{B}, \mu)$. 
Let $q_1(n), \dots, q_k(n)$ be polynomials with integer coefficients and distinct degrees. 
Let $r_1, \dots, r_k$ be real numbers with $r_i > 1$ for all $1 \leq i \leq k$ and satisfying $\sum\limits_{i=1}^k \frac{1}{r_i} < 1$.
Then, for any measurable functions $f_1, \dots, f_k$ on $X$ with $f_i \in L^{r_i} (\mu)$ for $1 \leq i \leq k$,
\[ \frac{1}{N} \sum_{n=1}^N f_1(T_1^{q_1(n)} x) \cdots f_k(T_k^{q_k(n)} x) \]
converge for almost every $x$.
\end{Theorem}

\subsection{Averages along primes}
\label{subsec3.2}
In this subsection, we establish a variant of Theorem \ref{thm2.17}, which deals with convergence along primes. 
Let $(p_n)_{n \in \mathbb{N}}$ denote the sequence of primes in increasing order.

\begin{Theorem}
\label{sec3.2:thm2.17}
Let $X = G/H$ be a nilmanifold. 
For $1 \leq i \leq k$, let $g_i(n) = \prod_{j=1}^{\ell_i} a_{ij}^{q_{ij} (n)}$, where $a_{ij} \in G$ and $q_{ij} \in \mathbb{Z}[n]$ for $1 \leq j \leq \ell_i$. Assume that $a_{i j_1} a_{i j_2} = a_{i j_2} a_{i j_1} (1 \leq j_1, j_2 \leq \ell_i)$ for each $1 \leq i \leq k$. 
Let $r_1, \dots, r_k$ be real numbers with $r_i > 1$ for all $1 \leq i \leq k$ and satisfying $\sum\limits_{i=1}^k \frac{1}{r_i} < 1$.
Then, for any measurable functions $f_1, \dots, f_k$ on $X$ with $f_i \in L^{r_i} (\mu_X)$ for $1 \leq i \leq k$, the averages
\begin{equation}
\frac{1}{N} \sum_{n=1}^{N} \prod_{i=1}^k f_i (g_i(p_n) x)
\end{equation}
converge for $\mu_X$-almost every $x$.
\end{Theorem}

The proof parallels that of Theorem \ref{thm2.17}: we combine Theorem \ref{main:thm:sec1} with the following two results.
We first recall Eisner's theorem for polynomial orbits along primes, which relies on the W-trick introduced by Green and Tao.

\begin{Theorem}[\cite{Eis}]
\label{Eis:polyprimeseq} 
Let $X = G/\Gamma$ be a nilmanifold and let $g(n)$ be a polynomial sequence.
For any $f \in C(X)$ and any $x \in X$, the limit
\[ \lim_{N \rightarrow \infty} \frac{1}{N} \sum_{n=1}^{N} f(g(p_n) x) \]
exists.
\end{Theorem} 

The second ingredient is the following pointwise convergence theorem of Mehlhop and S{\l}omian.
\begin{Theorem}[\cite{MeSl}]
\label{Thm:poly:prime} 
Let $T_1, \dots, T_{\ell}$ be commuting, invertible measure preserving transformations on $(X, \mathcal{B}, \mu)$ and let $q_1(n), \dots, q_{\ell}(n) \in \mathbb{Z}[n]$ be polynomials with integer coefficients. Then, for any $f \in L^r (\mu)$ with $r > 1$, the averages
\begin{equation*} 
 \frac{1}{N} \sum_{n=1}^{N} f(T_1^{q_1(p_n)} \cdots T_{\ell}^{q_{\ell}(p_n)} x)
\end{equation*}
converge for $\mu$-almost every $x$. 
\end{Theorem}

We conclude this subsection by presenting a variant of Theorem \ref{sec2:pointwiseconv-poly:2}, which deals with convergence along primes.
Recall that Rhin (\cite{Rh}) proved the prime analogue of Weyl's equidistribution theorem (see also \cite{BerKoSo}): if $q(n) \notin \mathbb{Q}[n] + \mathbb{R}$, then the sequence $(q(p_n))_{n \in \mathbb{N}}$ is uniformly distributed $\bmod \, 1$. 
Consequently, if $Q(n) = (q_1(n), \dots, q_m(n))$, where $q_1(n), \dots, q_m (n) \in \mathbb{R}[n]$ are rationally independent modulo $\mathbb{Q}[n] + \mathbb{R}$, then the sequence $(q_1(p_n), \dots, q_m(p_n))_{n \in \mathbb{N}}$ is uniformly distributed on $(\mathbb{T}^m, \lambda^m)$.

Applying Rhin's theorem, one immediately obtains the following consequence of Theorem \ref{sec3.2:thm2.17}.
\begin{Theorem}
\label{thm:translation:prime:torus}
Let $k, m \in \mathbb{N}$. For each $1 \leq i \leq k$, let $Q_i(n) = (q_{i1}(n), \dots, q_{im}(n))$, where $ q_{ij}(n) \in \mathbb{R}[n]$ for $1 \leq j \leq m$.
Let $r_1, \dots, r_k$ be real numbers such that $r_i > 1$ for all $i = 1, 2, \dots, k$ and $\sum_{i=1}^k \frac{1}{r_i} < 1$.  
Then for any measurable functions $f_1, \dots, f_k$ on $\mathbb{T}^m$ with $f_i \in L^{r_i} (\lambda^m)$ for $1 \leq i \leq k$, the averages
\begin{equation*}
 \frac{1}{N} \sum_{n=1}^{N} \prod_{i=1}^k f_i (x +  Q_i(p_n))  
\end{equation*}
converge for almost every $x \in \mathbb{T}^m$. 
Furthermore, if $q_{ij}(n) \, (1\leq i \leq k , 1 \leq j \leq m)$ are rationally independent modulo $\mathbb{Q}[n] + \mathbb{R}$, then
\begin{equation*}
\lim_{N \rightarrow \infty} \frac{1}{N} \sum_{n=1}^{N} \prod_{i=1}^k f_i (x +  Q_i(p_n))  = \prod_{i=1}^k \int_{\mathbb{T}^m} f_i \, d \lambda^m
\end{equation*}
for almost every $x \in \mathbb{T}^m$.
\end{Theorem}

\section{Piecewise monotone maps on the unit interval}
\label{piecewisemap}
Throughout this section, $(X,\mathcal{B},\lambda)$ denotes the probability space where $X=[0,1]$, $\mathcal{B}$ is the Borel $\sigma$-algebra, and $\lambda$ is Lebesgue measure on $X$.
In \cite{BerSon},  pointwise joint ergodicity of piecewise monotone maps on the unit interval was studied (see Subsection \ref{subsec:def:PM} below for the definition).
Here, we establish almost everywhere convergence results for more general ergodic averages involving piecewise monotone maps, thereby extending the results obtained in \cite{BerSon}.
We begin by recalling the notions and previous results needed in this section, and then establish our convergence results for several classes of sequences.

\subsection{Preliminaries on piecewise monotone maps}
\label{subsec:def:PM}

In this subsection, we recall several notions related to piecewise monotone maps, which will be used throughout this section.

A map $T:[0,1] \rightarrow [0,1]$ is called {\it piecewise monotone} if there exists a (finite or countable) partition  $\mathcal{A}$ of $[0,1]$ into (open, closed, or half-open) intervals with nonempty, pairwise disjoint interiors such that for each interval $I \in \mathcal{A}$, the restriction $T|_{\text{int}(I)}$ is continuous and strictly monotone.
We define the class $\mathcal{T}$ to consist of systems $(X, \mathcal{B}, \mu, T)$, where $\mu$ is a Borel probability measure on $X=[0,1]$ satisfying
\begin{equation} 
\label{eq:equiv:pmmaps}
\frac{1}{c} \mu (A) \leq \lambda (A) \leq c \mu (A)\,  \text{ for all } A \in \mathcal{B}
\end{equation}
for some $c \geq 1$, and $T: [0,1] \rightarrow [0,1]$ is a $\mu$-ergodic, piecewise monotone map. 
In addition, we assume the following conditions: 
\begin{enumerate}
\item The partition $\mathcal{A}$ generates the $\sigma$-algebra $\mathcal{B}$:  
$$\mathcal{B} = \bigvee\limits_{n=1}^{\infty} \sigma( \mathcal{A}^n) \mod \lambda,$$
where $\sigma (\mathcal{A}^n)$ denotes the sub-$\sigma$-algebra generated by the partition $\mathcal{A}^n \, \left(:=  \bigvee\limits_{j=0}^{n-1} T^{-j} \mathcal{A} \right)$.
\item The entropy of the partition $\mathcal{A}$ is finite: $$H(\mathcal{A}) := - \sum\limits_{I \in \mathcal{A}} \mu(I) \log \mu (I) < \infty.$$  
\end{enumerate}
For convenience, we write $(T, \mu, \mathcal{A}) \in \mathcal{T}$. 

Recall that the Kolmogorov-Sinai entropy $h(T)$ is defined by
\[ h(T) = \sup \{h(T, \mathcal{C}) : \mathcal{C} \text{ is a measurable partition with } H(\mathcal{C}) < \infty \}, \]
where $$h (T, \mathcal{C}) = \lim\limits_{n \rightarrow \infty} \frac{1}{n} H \left( \bigvee\limits_{j=0}^{n-1} T^{-j} \mathcal{C} \right).$$ 
It is well known (cf. \cite{Pe} or \cite{Walt}) that if $H(\mathcal{C}) < \infty$, then $h(T, \mathcal{C}) \leq H(\mathcal{C})$, and if  $\mathcal{A}$ generates the $\sigma$-algebra $\mathcal{B}$, then $h(T) = h(T, \mathcal{A})$. 
Therefore, any system belonging to $\mathcal{T}$ has finite entropy. 
 
Now, we introduce  two technical conditions, {\em properties E and M}, on the sequence of partitions $\mathcal{A}^n$, $n \in \mathbb{N}$.
To introduce the first condition, we recall the entropy equipartition property, which follows from the classical Shannon-McMillan-Breiman theorem (see, for instance, \cite{Pe}): 
for any $\epsilon >0$, there exists $N = N(\epsilon)$ such that for all $n \geq N$, 
\begin{equation} 
\label{SMB_eqn}
\mu \left( \{ x\in [0,1]: x \in A \text{ for some } A \in \mathcal{A}^n \text{ with } e^{- n(h(T) + \epsilon)} \leq \mu(A) \leq e^{- n (h(T) - \epsilon )}    \}  \right) \geq  1 -  \epsilon.
\end{equation}

For our purposes, we use the following quantitative strengthening of this property: 
\begin{Definition}
$(T, \mu, \mathcal{A})$ has  {\em property E} if for any $\epsilon >0$, there exists a constant $c_0 = c_0 (\epsilon) > 0$ such that, for all $n \in \mathbb{N}$,
\begin{equation}
\label{intro_eqn:propertyE}  
\mu \left( \{ x\in [0,1]: x \in A \text{ for some } A \in \mathcal{A}^n \text{ with } e^{- n(h(T) + \epsilon)} \leq \mu(A) \leq e^{- n (h(T) - \epsilon )}    \}  \right) \geq  1 -  \frac{c_0}{n}.
\end{equation}
\end{Definition}

The second condition, {\em property M}, can be viewed as a variant of a strong mixing condition that intertwines the $T$-invariant measure $\mu$ with the iterations $\lambda \circ T^{-n}$ of Lebesgue measure $\lambda$ as $n \rightarrow \infty$.

\begin{Definition}
$(T, \mu, \mathcal{A})$ has  {\em property M} 
if there exists a sequence $(b_n)_{n=0}^{\infty}$ of nonnegative real numbers with $\sum\limits_{n=0}^{\infty} b_n < \infty$  such that for any natural number $\ell$, any non-negative integer $n$, if $A \in \sigma (\mathcal{A}^{\ell})$ and  $B \in \mathcal{B}$,
\begin{equation}
\label{propertyB:eqn} 
\left| \lambda (A \cap T^{-(n+ \ell)} B)  - \lambda(A) \mu(B) \right| \leq b_n.
\end{equation}
\end{Definition}
As shown in \cite{BerSon}, times-$b$ maps, the Gauss map, and $\beta$-transformations possess properties E and M (see Section 3.3 in \cite{BerSon} for details).

We now present the pointwise joint ergodicity result established in  \cite{BerSon}.
\begin{Theorem} 
\label{thm4.3}
Let $(T_i, \mu_i, \mathcal{A}_i) \in \mathcal{T}$ for $i = 1, 2, \dots, k$.  
Suppose that for each $i = 1, 2, \dots, k$, $(T_i, \mu_i, \mathcal{A}_i)$ satisfies properties E and M. If the entropy values $h(T_1), \dots, h(T_k)$ are distinct,
then for any $f_1, \dots, f_k \in L^{\infty}(\lambda)$,
\begin{equation}
\lim_{N \rightarrow \infty} \frac{1}{N} \sum_{n=1}^{N}  f_1 ({T_1^n x})  f_2 ({T_2^n x}) \cdots  f_k ({T_k^n x}) = \prod_{i=1}^k \int f_i \, d \mu_i 
\end{equation}
for $\lambda$-almost every $x \in [0,1]$.  
\end{Theorem}

\begin{Remark}
By condition \eqref{eq:equiv:pmmaps}, we have $L^{r} (\mu_i) = L^r (\lambda)$. 
Moreover, by Theorem \ref{main:thm:sec1}, Theorem \ref{thm4.3} extends to $f_i \in L^{r_i} (\lambda)$, where $r_i \geq 1$ for $1 \leq i \leq k$ and $\sum_{i=1}^k \frac{1}{r_i} \leq 1$. 
\end{Remark}

We state the following classical lemma, which plays an instrumental role in proving the above theorem and will also be used later in Subsections \ref{subsec:PM1} - \ref{subsec:PM3}.  
\begin{Lemma}[Lemma 1.5 in \cite{Harm}]
\label{Lem:a.e.conv}
Let $(X, \mathcal{B}, \mu)$ be a probability space. Let $f_n(x), n \in \mathbb{N},$ be a sequence of nonnegative measurable functions on $X$. Let $(u_n)_{n \in \mathbb{N}}, (v_n)_{n \in \mathbb{N}}$ be sequences of real numbers such that \[ 0 \leq u_n \leq v_n \quad \text{for all } n \in \mathbb{N}.\] 
Define $V(N) := \sum\limits_{n=1}^N v_n$ and assume that $V(N) \rightarrow \infty$ as $N \rightarrow \infty$.
Suppose that there exists a constant $K$ such that for all sufficiently large integers $M_1,M_2$,
\begin{equation} 
\label{eq:6}
\int_X \left(  \sum_{M_1 \leq n < M_2} (f_n(x) - u_n) \right)^2 \, d \mu \leq K \sum_{M_1 \leq n < M_2} v_n. 
\end{equation}
Then for any $\epsilon >0$ and for $\mu$-almost every $x \in X$, 
\begin{equation}
\label{eq:7}
 \sum_{1 \leq n \leq N} f_n(x) = \sum_{1 \leq n \leq N} u_n + O \left(V (N)^{1/2} (\log (V(N) + 2))^{2/3 + \epsilon} + \max_{1 \leq n \leq N} u_n \right).
 \end{equation}
\end{Lemma}

\subsection{Ergodic averages along a sequence $(m_n)$ with positive lower density}
\label{subsec:PM1}

In this subsection, we prove the following result.
\begin{Theorem} 
\label{jointergodicity:conzetype}
Let $(T_i, \mu_i, \mathcal{A}_i) \in \mathcal{T}$ for $i = 1, 2, \dots, k$. 
Suppose that each $(T_i, \mu_i, \mathcal{A}_i)$ satisfies properties E and M and that the entropies $h(T_1), \cdots, h(T_k)$ are distinct. 
Let $(m_n)_{n \in \mathbb{N}}$ be an increasing sequence of positive integers such that $\underline{d}  (\{ m_n: n \in \mathbb{N}\}) > 0$. 
Let $r_1, \dots, r_k$ be real numbers such that $r_i \geq 1$ for $1 \leq i \leq k$ and $\sum_{i=1}^k \frac{1}{r_i} \leq 1$.
Then, for any measurable functions $f_1, \dots, f_k$ satisfying $f_i \in L^{r_i}(\lambda)$,
\begin{equation}
\label{eq:Thm_Intro_pje} 
\lim_{N \rightarrow \infty} \frac{1}{N} \sum_{n=1}^{N}  f_1 ({T_1^{m_n} x})   f_2 ({T_2^{m_n} x}) \cdots  f_k ({T_k^{m_n} x}) = \prod_{i=1}^k \int f_i \, d \mu_i 
\end{equation}
for $\lambda$-almost every $x \in [0,1]$.  
\end{Theorem}

We begin by recalling the following result of Conze. 
\begin{Theorem} [Theorem 4 in  \cite{Con}] \label{thm:Conze}
If $T$ is an automorphism with Lebesgue spectrum and $(m_n)_{n \in \mathbb{N}}$ is an increasing sequence of  positive integers with $\underline{d}  (\{ m_n: n \in \mathbb{N}\}) > 0$, then for any $f \in L^1$, the averages $\frac{1}{N} \sum\limits_{n=1}^N f (T^{m_n} x)$ converge almost everywhere.
\end{Theorem}
It was shown in Theorem 3.8 of \cite{BerSon} that if $(T, \mu, \mathcal{A})$ has property M, then $T$ is exact. Hence, its natural (or invertible) extension (see, for instance, \cite{EinWar,Pe}) is an automorphism with Lebesgue spectrum. 
Therefore, by applying Theorem \ref{thm:Conze} to the natural extension of $T$, we obtain the following lemma.
\begin{Lemma}
\label{lem:conze}
Let $(m_n)_{n \in \mathbb{N}}$ be an increasing sequence of positive integers with $\underline{d}  (\{ m_n: n \in \mathbb{N}\}) > 0$. 
If $(T, \mu, \mathcal{A})$ has property M, then for any $f \in L^1$, the averages
\begin{equation}
\label{Conze:eqn}
\frac{1}{N} \sum_{n=1}^N f (T^{m_n} x)
\end{equation}
converge for almost every $x$.
\end{Lemma}

By Theorem \ref{main:thm:sec1} and Lemma \ref{lem:conze}, it suffices to prove the following equidistribution result in order to establish Theorem \ref{jointergodicity:conzetype}. 
\begin{Theorem}
Let $(T_i, \mu_i, \mathcal{A}_i) \in \mathcal{T}$ for $i = 1, 2, \dots, k$. 
Suppose that each $(T_i, \mu_i, \mathcal{A}_i)$ satisfies properties E and M and that the entropies $h(T_1), \cdots, h(T_k)$ are distinct. 
Let $(m_n)_{n \in \mathbb{N}}$ be an increasing sequence of positive integers such that $\underline{d}  (\{ m_n: n \in \mathbb{N}\}) > 0$. 
Then, for $\lambda$-almost every $x$, the sequence $(T_1^{m_n}x, \cdots, T_k^{m_n} x)$ is equidistributed with respect to $\mu_1 \times \cdots \times \mu_k$.
\end{Theorem}

\begin{proof}
For $i = 1, 2, \dots, k$, let $\mathcal{A}_i^m =  \bigvee\limits_{j=0}^{m-1} T_i^{-j} \mathcal{A}_i$.
Note that $\mathcal{A}_i^m$ is a finite or countable partition of the unit interval $[0,1]$ and the elements of $\mathcal{A}_i^m$ are intervals, which are called cylinders of rank $m$ (with respect to $(T_i, \mu_i, \mathcal{A}_i)$).
Since $\mathcal{B} = \bigvee_{m=1}^{\infty} \sigma (\mathcal{A}_i^m)$ for all $i = 1, 2, \dots, k$,  any interval $J \subset [0,1]$ can be approximated in measure by finite unions of cylinders. 
Therefore, it suffices to show that for any $\ell \in \mathbb{N}$ and for any $A_i \in \mathcal{A}_i^{\ell}$, $i = 1, 2, \dots, k$, 
\begin{equation}
\label{eq:a.e.conv} 
\lim_{N \rightarrow \infty} \frac{1}{N} \sum_{n=1}^{N} \prod_{i=1}^k 1_{A_i} (T_i^{m_n} x) = \prod_{i=1}^k \mu_i(A_i) \quad \text{ for $\lambda$-almost every } x,
\end{equation}
which, in turn, implies that for $\lambda$-almost every $x$, $(T_1^{m_n} x, \dots, T_k^{m_n} x) $ is equidistributed with respect to $\mu_1 \times \cdots \times \mu_k$. 

We will derive \eqref{eq:a.e.conv} by applying Lemma \ref{Lem:a.e.conv} with
\[ f_n(x) = \prod_{i=1}^k 1_{A_i} (T_i^{m_n} x), \quad u_n = \prod_{i=1}^k \mu_i(A_i), \quad v_n =  \max (1,  \log n). \]
(Note that $f_n(x)$ and $v_n$ depend on $n$, whereas $u_n$ is constant.
Hence, the last term $\max\limits_{1 \leq n \leq N} u_n$ in \eqref{eq:7} is bounded independently of $N$ and can be omitted from consideration.)

For $M_1, M_2 \in \mathbb{N}$ with $M_1 < M_2$, define 
\begin{equation}
\label{indexset} 
I_{M_1, M_2} = \{(m,n): M_1+ \ell   \leq m < n \leq M_2 - \ell, n- m \geq \ell  \} \subset \mathbb{N}^2.
\end{equation}
We will use the following estimates established in Claims 1 and 2 in the proof of Theorem 4.1 in \cite{BerSon}. 
Since the entropies $h(T_1), \dots, h(T_k)$ are distinct, then there exist $\delta, \gamma > 0$ such that whenever $M_1 < M_2 \leq (1+ \delta) M_1$, the following estimates hold:
 
(i) for $(m,n) \in I_{M_1, M_2}$,
\begin{equation}
\lambda \left( \bigcap_{i=1}^k \left(T_i^{-m} A_i \bigcap T_i^{-n} A_i \right) \right) = \prod_{i=1}^k \mu_i(A_i)^2 + c_{m,n},
\end{equation}
where $$|c_{m,n}| = O \left( b_{m-M_1 - \ell} + b_{n-m- \ell} + \frac{1}{M_1} + e^{-\gamma M_1} \right)$$

(ii) for $M_1+ \ell \leq m \leq M_2 - \ell$,
\begin{equation}
\lambda \left(\bigcap_{i=1}^k T_i^{-m} A_i \right) = \prod_{i=1}^k \mu_i(A_i) + d_{m},
\end{equation}
where $$\sum\limits_{m = M_1 + \ell}^{M_2 - \ell} |d_{m}| = O(1).$$ 

Now let $J:=\{m_n: n \in \mathbb{N}\}$. For $M_1 < M_2$, define $K_{M_1, M_2} = |J \cap [M_1, M_2)|$ and
$$J_{M_1, M_2} := I_{M_1, M_2} \cap \{(m_{n_1},m_{n_2}): n_1, n_2 \in \mathbb{N} \}.$$
Then, by (i) and (ii), we have the following. 
First,  for $(m_{n_1},m_{n_2}) \in J_{M_1, M_2}$,
\begin{equation}
\label{estimate:pje1}
\lambda \left( \bigcap_{i=1}^k \left(T_i^{-m_{n_1}} A_i \bigcap T_i^{-m_{n_2}} A_i \right) \right) = \prod_{i=1}^k \mu_i(A_i)^2 + c_{m_{n_1},m_{n_2}},
\end{equation}
where 
\begin{align*}
\sum\limits_{(m_{n_1},m_{n_2}) \in J_{M_1, M_2}} |c_{m_{n_1},m_{n_2}}| 
&\leq \sum_{M_1+ \ell \leq m_{n_1} < M_2 - \ell} \quad \sum_{m_{n_1} + \ell \leq m_{n_2} < M_2 - \ell}  O\left( b_{m_{n_1}-M_1 - \ell} + b_{m_{n_2}-m_{n_1}- \ell} + \frac{1}{M_1} + e^{-\gamma M_1} \right) \\
&\leq \sum_{M_1+ \ell \leq m_{n_1} < M_2 - \ell} O\left( b_{m_{n_1}-M_1 - \ell} \cdot K_{M_1, M_2} + 1 \right)
=  O(K_{M_1, M_2}),
\end{align*}
since $\sum_{n=0}^{\infty} b_n < \infty$ and $M_2 - M_1 \leq \delta M_1$.
Second, for $M_1+ \ell \leq m_n \leq M_2 - \ell$,
\begin{equation}
\label{estimate:pje2}
\lambda \left(\bigcap_{i=1}^k T_i^{-m_{n}} A_i \right) = \prod_{i=1}^k \mu_i(A_i) + d_{m_n},
\end{equation}
where 
$$\sum\limits_{m_n \in [M_1 + \ell, M_2 - \ell] } |d_{m_n}| \leq \sum\limits_{m = M_1 + \ell}^{M_2 - \ell} |d_{m}| = O(1).$$ 

By \eqref{estimate:pje1} and \eqref{estimate:pje2}, expanding the square and separating the diagonal and off-diagonal terms, we obtain
\begin{align*} 
&\int_{0}^1 \left( \sum_{M_1 \leq m_n < M_2} \left( \prod_{i=1}^k 1_{A_i} (T_i^{m_n} x) - \prod_{i=1}^k \mu_i(A_i)\right)  \right)^2 \, d \lambda \\
&= 2 \int_0^1 \sum_{(m_{n_1},m_{n_2}) \in J_{M_1, M_2}} \left( \prod_{i=1}^k 1_{A_i} (T_i^{m_{n_1}} x) - \prod_{i=1}^k \mu_i(A_i)\right) \left( \prod_{i=1}^k 1_{A_i} (T_i^{m_{n_2}} x) - \prod_{i=1}^k \mu_i(A_i)\right) \, d \lambda   + O (K_{M_1, M_2}) \\
&= O \left( \sum_{(m_{n_1},m_{n_2}) \in J_{M_1, M_2}} |c_{m_{n_1}, m_{n_2}}| \right)  + O \left( \sum_{M_1+ \ell \leq m_n \leq M_2- \ell} |d_{m_n}| \right) K_{M_1,M_2} + O(K_{M_1,M_2}) \\
& = O (K_{M_1,M_2}).
\end{align*}

Since $\underline{d} (\{ m_n : n \in \mathbb{N} \}) >0$, there exists a fixed constant $A \geq 1$ such that $m_n \leq A n$ for all sufficiently large $n$.  
Hence, for any $M < N$, we have $ m_{M} \geq  M$ and $m_N \leq A N$ if $M$ is sufficiently large.
We partition the interval $[m_{M}, m_N)$, which is contained in $[M, AN)$, into $s$ intervals $I_1, \dots, I_s$, where each $I_j = [M_1^j, M_2^j)$ satisfies $M_2^j \leq (1+\delta)M_1^j$ and $s = O(\log N)$.
Note that $\sum_{j=1}^s K_{M_1^j, M_2^j} = N-M$.
By the Cauchy-Schwarz inequality, we obtain 
\begin{align*}
& \int_{0}^1 \left( \sum_{n=M}^{N-1}  \left(  \prod_{i=1}^k 1_{A_i} (T_i^{m_n} x) - \prod_{i=1}^k \mu_i(A_i) \right) \right)^2 \, d \lambda 
 \leq s \cdot \sum_{j=1}^s \int_{0}^1 \left( \sum_{M_1^j \leq m_n < M_2^j} \left( \prod_{i=1}^k 1_{A_i} (T_i^{m_n} x) - \prod_{i=1}^k \mu_i(A_i)\right)  \right)^2 \, d \lambda   \\
&\quad =  s \cdot \sum_{j=1}^s O \left( K_{M_1^j, M_2^j} \right) = s \cdot O (N-M)  = O ((N-M) \log N). 
 \end{align*}
Note also that 
\begin{equation*}
     (N-M)\log N = N \log N - M \log N \leq N \log N - M \log M = O \left(\sum\limits_{n=M}^{N-1} \log n \right) 
    = O \left(\sum\limits_{n=M}^{N-1} v_n \right).
\end{equation*}
 Therefore, Lemma \ref{Lem:a.e.conv} implies that for any $\epsilon >0$ and for $\lambda$-almost every $x$,
 \begin{equation*}
 \sum_{1 \leq n \leq N} \prod_{i=1}^k 1_{A_i} (T_i^{m_n} x) = \sum_{1 \leq n \leq N} \prod_{i=1}^k \mu_i(A_i) + O \left( (N \log N)^{1/2} (\log (N \log N + 2))^{2/3 + \epsilon}  \right),
 \end{equation*}
 which, in turn, gives \eqref{eq:a.e.conv}.  
\end{proof}

\subsection{Ergodic averages along sequences from Hardy fields}
\label{subsec:PM2}

In this subsection, we deal with ergodic averages along sequences from Hardy fields.

We first recall the definition and some basic facts about Hardy fields. 
Let $B$ denote the set of germs at $+\infty$ of continuous real functions on $\mathbb{R}$. Note that $B$ forms a ring with respect to pointwise addition and multiplication. 
A {\it Hardy field} $\mathcal{H}$ is a subfield of $B$ which is closed under differentiation.

A classical example of a Hardy field is the field $\mathcal{LE}$ of logarithmico-exponential functions introduced in \cite{Har1} and \cite{Har2}, which consists of all functions that can be constructed from the real constants, the functions $e^t$ and $\log t$, and the operations of addition, multiplication, division and composition of functions.

Given two functions $u$ and $v$ in a Hardy field, we write $u \prec v$ (or $v \succ u$) if $\lim\limits_{t \rightarrow \infty} \frac{u(t)}{v(t)} = 0$. 
A function $u$ in a Hardy field  is said to be {\it subpolynomial} if $u(t) \prec t^n$ for some $n \in \mathbb{N}$.
A subpolynomial function $w(t)$ is called {\it non-polynomial} if, for every $k \in \mathbb{N} \cup \{0\}$, either $w(t) \prec t^k$ or $t^k \prec w(t)$. 
It is known (see Lemma 3.1 in \cite{BKQW}) that for any subpolynomial $u(t)$ in a Hardy field, there exists the following unique decomposition, which is called the {\it canonical decomposition}:
\[ u(t) = q(t) + w(t),\]
where $q(t)$ is a polynomial, $w(t)$ is non-polynomial and $w(t) \prec c_s t^s$ for each non-zero term $c_s t^s$ of $q(t)$. 

In \cite{Bou2}, Bourgain established pointwise convergence of ergodic averages along the sequence $([q(n)])_{n \in \mathbb{N}}$, where $q(t) \in \mathbb{R}[t]$. 
Later, in  \cite{BKQW}, Boshernitzan, Kolesnik, Quas and Wierdl investigated conditions for pointwise convergence of the ergodic averages involving a function in Hardy fields. 

\begin{Theorem}[\cite{Bou2}, \cite{BKQW} and \cite{BerMonSon}]
\label{thm:BKQW}
Let $u(t)$ be a subpolynomial function in a Hardy field and have the canonical decomposition $q(t) + w(t)$. 
Suppose that $w(t) =0$ or there exist $\epsilon >0$ such that $t^{\epsilon} \prec w(t)$. 
Then for any measure preserving system $(X, \mathcal{B}, \mu, T)$ and for any $f \in L^2(\mu)$, the averages 
\[  \frac{1}{N} \sum_{n=1}^N f (T^{[u(n)]} x) \]
converge for $\mu$-almost every $x$.
\end{Theorem}

\begin{Remark}
The case $w(t) =0$ was treated in \cite{Bou2} while the case  $t^{\epsilon} \prec w(t)$ follows from Theorem 9.1 in \cite{BKQW}. 
The proof of Theorem 9.1 in \cite{BKQW} requires the condition $\deg (q) \geq 2$. However, the theorem still holds for the case where $\deg(q) =0$ or $1$. (See Theorem 1.8 in \cite{BerMonSon}.) 
\end{Remark}

Now let us prove the following equidistribution result.
\begin{Theorem}
\label{thm:pm:hardy}
Let $u_1(x), \dots, u_k(x) \in \mathcal{H}$ be subpolynomial functions such that $\lim\limits_{x \rightarrow \infty} \frac{u_i(x)}{x} \geq 1$ for $1 \leq i \leq k$. Let $(T_i, \mu_i, \mathcal{A}_i) \in \mathcal{T}$ for $1 \leq i \leq k$. 
Suppose that $(T_i, \mu_i, \mathcal{A}_i)$  satisfies properties E and M for all $i = 1, 2, \dots, k$ and 
\begin{equation}
\label{entropy-distinct-var}
\lim_{x \rightarrow \infty} \frac{h (T_{i+1}) \, u_{i+1} (x)}{h (T_i) \, u_i(x) } > 1
\end{equation}
for $i= 1, 2, \dots, k-1$.
Then, for $\lambda$-almost every $x$,
\[  (T_1^{[u_1(n)]} x, \dots, T_k^{[u_k(n)]} x)_{n \in \mathbb{N}} \] 
is equidistributed with respect to $\mu_1 \times \cdots \times \mu_k$.  
\end{Theorem}

The following lemma is useful for proving this result. 
\begin{Lemma}
\label{Lemma:Hardygrowth}
Let $u(x) \in \mathcal{H}$ be a subpolynomial function such that $\lim\limits_{x \rightarrow \infty} u(x) = \infty$. 
Then there is $A > 0$ such that for sufficiently large $x$, 
\begin{equation}
\label{sec3-lemma-eqn}
\frac{u(cx)}{u(x)} \leq e^{(c-1)A}
\end{equation}
 for any $c > 1$. 
 Therefore, for any $\delta > 0$, there exists $\delta_0 > 0$ such that if $M_1$ is sufficiently large and $M_2 \leq (1+ \delta_0) M_1$, then $u (M_2) \leq (1 + \delta) u(M_1)$.
\end{Lemma}

\begin{proof}
Since $u(x)$ is a subpolynomial and $\lim\limits_{x \rightarrow \infty} u(x) = \infty$, $\frac{\log u(x)}{\log x}$ is bounded above, so we have
\[ \lim_{x \rightarrow \infty} \frac{\log u(x)}{\log x}\]
is finite. 
Since $u(x) \in \mathcal{H}$, $ \lim_{x \rightarrow \infty} \frac{x u'(x)}{u(x)}$ exists.
Applying L'Hospital's rule, we have
\[ \lim_{x \rightarrow \infty} \frac{x u'(x)}{u(x)} =  \lim_{x \rightarrow \infty} \frac{\log u(x)}{\log x},\] 
therefore, there exists $A>0$ such that  if $x$ is sufficiently large,  
\[  \frac{x u'(x)}{u(x)} \leq A. \]
For $c>1$, by the mean value theorem, there is $c_0$ with $1 < c_0 < c$ such that 
\begin{equation}
\log u(cx) - \log u(x) = \frac{u'(c_0 x)}{u(c_0 x)}  (cx -x) = \frac{c_0 x u'(c_0 x)}{u(c_0 x)} \cdot \frac{c-1}{c_0} \leq (c-1)A. 
\end{equation} 
Therefore, \eqref{sec3-lemma-eqn} follows.
The last assertion follows by choosing $\delta_0>0$ sufficiently small so that $e^{A\delta_0}\leq 1+\delta$.
\end{proof}

Before proving Theorem \ref{thm:pm:hardy}, we note that the condition \eqref{entropy-distinct-var} and $\lim\limits_{x \rightarrow \infty} \frac{u_i(x)}{x} \geq 1$ imply the existence of sufficiently small $\epsilon, \delta, \gamma >0$ such that for sufficiently large $x$,
\[ \frac{ (h (T_{i+1}) - \epsilon) u_{i+1} (x) }{ (h(T_i) + \epsilon) u_i(x)} \geq 1 + \delta + \frac{\gamma x}{(h(T_i) + \epsilon) u_i(x)}.\]
Equivalently,
\begin{equation}
h(T_{i+1}) \, u_{i+1} (x) - (1+ \delta) \, h (T_i) \, u_i(x) - \epsilon \, u_{i+1} (x) - (1+\delta) \, \epsilon \, u_i(x) \geq \gamma x. 
\end{equation}

\begin{proof}[Proof of Theorem \ref{thm:pm:hardy}]
As in the proof of Theorem \ref{jointergodicity:conzetype}, it is sufficient to show that for any $\ell \in \mathbb{N}$ and for any $A_i \in \mathcal{A}_i^{\ell} \, \left(:= \bigvee\limits_{j=0}^{\ell-1} T_i^{-j} \mathcal{A}_i \right)$, $i = 1, 2, \dots, k$, 
\begin{equation}
\label{thm3.4:eq:a.e.conv} 
\lim_{N \rightarrow \infty} \frac{1}{N} \sum_{n=1}^{N} \prod_{i=1}^k 1_{A_i} (T_i^{[u_i(n)]} x) = \prod_{i=1}^k \mu_i(A_i) \quad \text{ for $\lambda$-almost every } x.
\end{equation}
This result implies that for $\lambda$-almost every $x$, $(T_1^{[u_1(n)]} x, \dots, T_k^{[u_k(n)]} x) $ is equidistributed with respect to $\mu_1 \times \cdots \times \mu_k$. 

Let us denote $h_i = h(T_i)$ for simplicity. 
Choose  $\epsilon, \delta, \gamma > 0$ small enough so that for $i = 1, 2, \dots, k-1$, 
\begin{equation}
\label{thm3.4:gamma}
h_{i+1} u_{i+1} (x)  - (1+\delta)h_{i} u_i(x) - \epsilon u_{i+1}(x)  - (1+ \delta) \epsilon u_i(x) \geq \gamma x
\end{equation}
for sufficiently large $x$.

Since $(T_i, \mu_i, \mathcal{A}_i) \in \mathcal{T}$ for $i=1, 2, \dots, k$, there exists $c \geq 1$ such that $\frac{1}{c} \mu_i \leq \lambda \leq c \mu_i$ for all $i = 1, 2, \dots, k$.
By Lemma \ref{Lemma:Hardygrowth}, pick $\delta_0 > 0$ small such that for sufficiently large $M_1$, if $M_2 \leq (1+ \delta_0) M_1$, then $u_i (M_2) \leq (1 + \delta) u_i(M_1)$ for $i = 1, 2, \dots, k$. 
Since $\lim\limits_{x \rightarrow \infty} \frac{u_i(x)}{x} \geq 1$, we can find $\ell_0 \in \mathbb{N}$ such that if $m$ and $n$ are sufficiently large and $n-m \geq \ell_0$, then $[u_i(n)] - [u_i(m)] \geq \ell +1 $ for all $i = 1, 2, \dots, k$.

For $M_1, M_2 \in \mathbb{N}$ with $M_1 < M_2 \leq (1+\delta_0)M_1$, let 
\begin{equation}
\label{thm3.4:indexset} 
I_{M_1, M_2} = \{(m,n): M_1+\ell_0 \leq m < n \leq M_2 - \ell_0, n- m \geq \ell_0 \} \subset \mathbb{N}^2.
\end{equation}

We will prove the following two claims:
 
Claim 1. For $(m,n) \in I_{M_1, M_2}$,
\begin{equation}
\label{thm3.4:estimate:pje1}
\lambda \left( \bigcap_{i=1}^k \left(T_i^{-[u_i(m)]} A_i \bigcap T_i^{-[u_i(n)]} A_i \right) \right) = \prod_{i=1}^k \mu_i(A_i)^2 + c_{m,n},
\end{equation}
where $\sum\limits_{(m,n) \in I_{M_1, M_2}} |c_{m,n}| = O(M_2 - M_1)$.

Claim 2. For $M_1+ \ell_0 \leq m \leq M_2 - \ell_0$,
\begin{equation}
\label{thm3.4:estimate:pje2}
\lambda \left(\bigcap_{i=1}^k T_i^{-[u_i(m)]} A_i \right) = \prod_{i=1}^k \mu_i(A_i) + d_{m},
\end{equation}
where $\sum\limits_{m = M_1 +\ell_0}^{M_2 - \ell_0} |d_{m}| = O(1)$. 

As in the proof of Theorem \ref{jointergodicity:conzetype}, Claims 1 and 2 imply that for $M_1 < M_2 \leq (1+ \delta_0) M_1$,
\begin{equation} 
\label{eq:a.e.conv:mid}
\int_{0}^1 \left( \sum_{M_1 \leq n < M_2} \left( \prod_{i=1}^k 1_{A_i} (T_i^{[u_i(n)]} x) - \prod_{i=1}^k \mu_i(A_i)\right)  \right)^2 \, d \lambda =
O (M_2 -M_1),
\end{equation}
thus, for any sufficiently large $M < N$, 
\begin{equation}
 \int_{0}^1 \left( \sum_{n=M+1}^N  \left(  \prod_{i=1}^k 1_{A_i} (T_i^{[u_i(n)]} x) - \prod_{i=1}^k \mu_i(A_i) \right) \right)^2 \, d \lambda = O (N  \log N - M \log M). 
 \end{equation}
By Lemma \ref{Lem:a.e.conv}, for any $\epsilon_0 >0$ and for $\lambda$-almost every $x$,
 \begin{equation*}
 \label{eq4.9}
 \sum_{1 \leq n \leq N} \prod_{i=1}^k 1_{A_i} (T_i^{[u_i(n)]} x) = \sum_{1 \leq n \leq N} \prod_{i=1}^k \mu_i(A_i) + O \left( (N \log N)^{1/2} (\log (N \log N + 2))^{2/3 + \epsilon_0}  \right),
 \end{equation*}
 which, in turn, gives \eqref{thm3.4:eq:a.e.conv}.  

Now let us prove Claim 1 (the proof of Claim 2 is analogous and is omitted). 
In what follows, we tacitly assume that $\epsilon, \delta, \gamma$ satisfy \eqref{thm3.4:gamma}.
We introduce the notation $\mathfrak{g}_i^n$ and $\mathfrak{b}_i^n$ for $i=1, 2, \dots, k$ and for all $n \in \mathbb{N}$:
there is a partition
\[ \mathcal{A}_i^n   = \mathfrak{g}_i^n  \cup \mathfrak{b}_i^{n} \]
such that 
\begin{enumerate}
\item $\mathfrak{g}_i^n = \{ I \in \mathcal{A}_i^n : \frac{1}{c} e^{- n (h_i + \epsilon)} \leq \lambda (I) \leq c e^{-n (h_i - \epsilon)} \}$
\item $\mathfrak{b}_i^n = \mathcal{A}_i^n  \setminus \mathfrak{g}_i^n$.
\end{enumerate}
Since $(T_i, \mu_i, \mathcal{A}_i)$ has property E, there is a real number $a = a(\epsilon) > 0$ such that for $i = 1, 2, \dots, k$,
\begin{equation}
\label{constant-a}
\lambda \left( \bigcup_{B \in \mathfrak{b}_i^n} B \right) \leq \frac{a}{n}.
\end{equation} 

In addition, since $(T_i, \mu_i, \mathcal{A}_i)$ has property M, there exists a sequence $(b_n)_{n=0}^{\infty}$ of nonnegative real numbers with $\sum\limits_{n=0}^{\infty} b_n < \infty$ such that for $i = 1, 2, \dots, k$,
 if $A \in \sigma (\mathcal{A}_i^{\ell})$ and $B \in \mathcal{B}$,
\[ | \lambda (A \cap T_i^{-(n+ \ell)} B)  - \lambda(A) \mu_i(B)| \leq b_n \text{ for any } n \in \mathbb{N}.\]

To show \eqref{thm3.4:estimate:pje1}, we will need the following result: 

Claim 3: For $q = 1, 2, \dots, k$, for $(m,n) \in I_{M_1, M_2}$, there exist sets $I^q$ and $J^q$ such that 
\[  \bigcap_{i=1}^q (T_i^{- [u_i (m)]} A_i \cap T_i^{- [u_i(n)]} A_i) =  I^{q} \cup J^{q} \]
where
\begin{enumerate}
\item  $I^q \in \sigma (\mathcal{A}_{q}^{[u_q(n)] + \ell})$  
and
$$ \lambda (I^q)  = \prod\limits_{i=1}^q \mu_i (A_i)^2 + O \left( \sum_{i=1}^q \left( b_{ [u_i(m)] - [u_i(M_1)]- \ell} + b_{ [u_i(n)] - [u_i(m)]- \ell} \right)  + \frac{1}{M_1}  \right),$$
\item $J^q$ is a set which is disjoint from $I^q$, and satisfies $\lambda (J^q) = O \left( \frac{1}{M_1}  \right)$.
\end{enumerate}

Note that if Claim 3 holds, then we have  
\[|c_{m,n}| = O \left(  \sum_{i=1}^k \left( b_{ [u_i(m)] - [u_i(M_1)]- \ell} + b_{ [u_i(n)] - [u_i(m)]-\ell} \right)  + \frac{1}{M_1}  \right)\] 
and so \[ \sum_{(m,n) \in I_{M_1, M_2}} |c_{m,n}|= O(M_2 - M_1),\]
which implies Claim 1.

We prove Claim 3 by induction. 
For $q = 1$, take $ I^1 := T_1^{- [u_1(m)]} A_1 \cap T_1^{- [u_1(n)]} A_1 \in \sigma (\mathcal{A}_{1}^{[u_1(n)] + \ell} )$ and $J^1 = \emptyset$.
Moreover, by property M of $(T_1, \mu_1, \mathcal{A}_1)$, we have
\begin{align*}
\lambda (I^1) &= \lambda (T_1^{-[u_1(m)]} A_1 \cap T_1^{-[u_1(n)]} A_1)  \\
&= \lambda (T_1^{-[u_1(m)]}A_1 \cap T_1^{- (([u_1(n)]-[u_1(m)]- \ell) +([u_1(m)]+ \ell))} A_1) \\
&= \lambda(T_1^{-[u_1(m)]}A_1) \cdot \mu_1(A_1) + O \left( b_{[u_1(n)]-[u_1(m)]- \ell}  \right) \quad \quad (\text{by property M}) \\
&= \lambda (X \cap T_1^{-(([u_1(m)] -[u_1(M_1)] - \ell) + ([u_1(M_1)] + \ell)) } A_1) \cdot \mu_1(A_1) + O \left( b_{[u_1(n)]-[u_1(m)]- \ell}  \right) \\
&= \mu_1(A_1)^2 + O  \left( b_{[u_1(m)]-[u_1(M_1)]- \ell} + b_{[u_1(n)]-[u_1(m)]- \ell}  \right) \quad \quad  (\text{by property M})
\end{align*}

To continue the induction, we need to establish the following statement. 

Claim 4.
Given $I^q \in \sigma (\mathcal{A}_{q}^{[u_q(n)] + \ell})$, one can write
\[ I^q = H_1^q \cup H_2^q,\]
where  
\begin{itemize}
\item $H_1^q $ is a union of some cylinders in $ \mathfrak{g}_{q+1}^{[u_{q+1} (M_1)]}$,
\item $\lambda (H_2^q) = O (\frac{1}{M_1})$,
\item $H_1^q \cap H_2^q = \emptyset$.
\end{itemize}

{\em Proof of  Claim 4.} 
Write $I^q = (\bigcup_{i=1}^{s} I_i^q) \bigcup R$, where
\begin{enumerate}
\item $I_{i}^q \in \mathfrak{g}_q^{[u_q(n)]+ \ell}$, so  
\begin{equation*}
\lambda (I_i^q) \geq \frac{1}{c} e^{-([u_q(n)]+ \ell) (h_q + \epsilon)} \geq \frac{1}{c} e^{- [u_q(M_2)] (h_q + \epsilon)},
\end{equation*}
\item $R$ is a union of sets in $\mathfrak{b}_q^{[u_q(n)]+ \ell}$, so $\lambda (R) = O \left( \frac{1}{M_1} \right).$  
\end{enumerate}

Since $\sum\limits_{i=1}^{s} \lambda (I_i^q)  = \lambda \left( \bigcup\limits_{i=1}^{s} (I_i^q) \right) \leq 1$, 
we have $s \frac{1}{c} e^{- [u_q(M_2)] (h_q + \epsilon)} \leq 1$, which implies
\begin{equation}
\label{thm3.4:estimate:s(q):sec4} 
s \leq c e^{ u_q(M_2) (h_q + \epsilon)} \leq c e^{(1+ \delta) u_q (M_1) (h_q + \epsilon)}.
\end{equation}

Assume that $\mathfrak{g}_{q+1}^{[u_{q+1}(M_1)]}$ is comprised of intervals $U_1, \dots, U_r$, where  $U_i$ are subintervals of the interval $[0,1]$ having disjoint interiors. 
If $\mathfrak{b}_{q+1}^{[u_{q+1}(M_1)]} = \emptyset$, then $U_1, \dots, U_r$ form a partition of the unit interval $[0,1]$.
Otherwise, the complement of $U_1, \dots, U_r$ can be written as a finite union of intervals $V_1, \dots, V_d,$ each of which is a union of cylinders from $\mathfrak{b}_{q+1}^{[u_{q+1}(M_1)]}$, so that $U_1, \dots, U_r, V_1, \dots, V_d$ form a partition $\mathcal{P}$ of $[0,1]$. 
For each interval $I_i^q$,  there exist a finite family of intervals $I_{i,j}^q$ $(1 \leq j \leq t_i)$ and two intervals $K_{i,1}$ and $K_{i,2}$ in $\mathcal{P}$ such that 
\[ \bigcup_{j=1}^{t_i} I_{i,j}^q \subset \overline{I_i^q} \subset \left( \bigcup_{j=1}^{t_i} \overline{I_{i,j}^q} \right) \bigcup \left( \overline{ K_{i,1}} \cup \overline{K_{i,2}} \right). \]

Let $H_1^q$ be the union of intervals $I_{i,j}^q, 1 \leq i \leq s, 1 \leq j \leq t_i$ which belong to $\mathfrak{g}_{q+1}^{[u_{q+1}(M_1)]}$. 
Let $H_2^q = \left( \left(\bigcup_{i=1}^{s} I_i^q \right) \setminus H_1^q \right) \bigcup R$. 
To finish the proof of Claim 4, it remains to show that 
$$\lambda  \left( \left(\bigcup_{i=1}^{s} I_i^q \right) \setminus H_1^q \right) = O \left( \frac{1}{M_1} + e^{-\gamma M_1} \right).$$
Note that $\bigcup_{i=1}^{s} I_i^q \setminus H_1^q$ is covered by at most $2 s$  intervals from $\mathfrak{g}_{q+1}^{ [u_{q+1} (M_1)]}$ and - possibly - by  some intervals from $ \mathfrak{b}_{q+1}^{ [u_{q+1}(M_1)]}$. 
Since $\lambda (J) \leq c e^{- [u_{q+1} (M_1)] (h_{q+1} - \epsilon)}$ for any cylinder $J \in \mathfrak{g}_{q+1}^{[u_{q+1} (M_1)]}$,
\begin{equation}
\label{thm3.4:eq:estH}
\lambda\left( \left( \bigcup_{i=1}^{s} I_i^q \right) \setminus H_1^q \right) \leq \lambda \left(\bigcup_{B \in \mathfrak{b}_{q+1}^{ [u_{q+1} (M_1)]}} B \right) + 2 s c e^{- [u_{q+1} (M_1)] (h_{q+1} - \epsilon)}.
\end{equation}

By property E, 
\begin{equation}
\label{thm3.4:eq4.12} 
\lambda \left( \bigcup_{B \in  \mathfrak{b}_{q+1}^{[u_{q+1} (M_1)]}} B \right) = O  \left(\frac{1}{u_{q+1} (M_1)}\right) = O \left( \frac{1}{M_1} \right).
\end{equation}
By \eqref{thm3.4:gamma} and \eqref{thm3.4:estimate:s(q):sec4},
\begin{equation}
\label{thm3.4:eq4.13}
2 s c e^{- [u_{q+1} (M_1)] (h_{q+1} - \epsilon)} \leq  2 c^2 e^{- (u_{q+1} (M_1) - 1) (h_{q+1} - \epsilon) + (1+ \delta) u_{q}(M_1) (h_q + \epsilon)}  = O( e^{- \gamma M_1})
\end{equation}
Putting \eqref{thm3.4:eq:estH}, \eqref{thm3.4:eq4.13}, and \eqref{thm3.4:eq4.12} together, we get 
$$
\lambda\left( \left( \bigcup_{i=1}^{s} I_i^q \right) \setminus H_1^q \right) 
= O \left( \frac{1}{M_1} + e^{-\gamma M_1} \right) = O \left( \frac{1}{M_1} \right).  
$$
This completes the proof of Claim 4.

Now suppose that Claim 3 holds for $q$. By Claim 4,  
\[\bigcap_{i=1}^q (T_i^{-[u_i(m)]} A_i \cap T_i^{- [u_i(n)]} A_i) = H_1^q  \cup H_2^q \cup J^q, \]
where $H_1^q \in  \sigma (\mathcal{A}_{q+1}^{[u_{q+1} (M_1)]})$ and $\lambda (H_2^q \cup J^q) = O(\frac{1}{M_1})$.
Take 
$$I^{q+1} = H_1^q \cap T_{q+1}^{- [ u_{q+1} (m)]} A_{q+1}  \cap T_{q+1}^{- [u_{q+1} (n)]} A_{q+1}  \in \sigma (\mathcal{A}_{q+1}^{[u_{q+1} (n)] + \ell})$$ 
and 
$$J^{q+1} = (H_2^q \cup J^q )\cap T_{q+1}^{- [ u_{q+1} (m)]} A_{q+1}  \cap T_{q+1}^{- [u_{q+1} (n)]} A_{q+1}. $$
Note that $J^{q+1} \subset H_2^q \cup J^q$, so $\lambda (J^{q+1}) = O( \frac{1}{M_1})$.

Now, utilizing the fact that $(T_{q+1}, \mu_{q+1}, \mathcal{A}_{q+1})$ has property M, we obtain 
\begin{align} 
\label{thm3.4:eqn:comp}
\lambda(I^{q+1}) &= \lambda \left( H_1^q \cap T_{q+1}^{-[u_{q+1}(m)]} A_{q+1} \cap T_{q+1}^{-[u_{q+1}(n)]} A_{q+1} \right)  \notag \\
&= \lambda \left(H_1^q \cap T_{q+1}^{-[u_{q+1}(m)]} A_{q+1} \right) \mu_{q+1} (A_{q+1}) + O(b_{[u_{q+1}(n)]-[u_{q+1}(m)]-\ell})  \notag \\
&= \lambda(H_1^q) \mu_{q+1} (A_{q+1})^2 + O(b_{[u_{q+1}(m)]-[u_{q+1}(M_1)]- \ell} + b_{[u_{q+1}(n)]-[u_{q+1}(m)]- \ell}).
\end{align}
(We use that $H_1^q \cap T_{q+1}^{-[u_{q+1}(m)]} A_{q+1} \in \sigma \left(\mathcal{A}_{q+1}^{[u_{q+1}(m)]+ \ell} \right)$ for the first application of property M and  $H_1^q \in \sigma \left( \mathcal{A}_{q+1}^{[u_{q+1} (M_1)]} \right) \subset \sigma \left( \mathcal{A}_{q+1}^{[u_{q+1}(M_1)] + \ell} \right)$ for the second application of property M.)

Since $\lambda (H_1^q) = \lambda (I^q) + O(\frac{1}{M_1})$, Claim 3 holds for $q+1$. This proves Claim 3 and hence Theorem \ref{thm:pm:hardy}.
\end{proof}

By approximating bounded measurable functions by continuous functions in $L^2(\lambda)$ and using
Theorem \ref{thm:pm:hardy} to continuous approximations of bounded measurable functions in $L^2$, we obtain the following $L^2$-convergence result.
\begin{Theorem}
\label{thm:pm:hardy:mean}
Let $u_1(x), \dots, u_k(x) \in \mathcal{H}$ be subpolynomial functions such that $\lim\limits_{x \rightarrow \infty} \frac{u_i(x)}{x} \geq 1$ for $1 \leq i \leq k$. Let $(T_i, \mu_i,  \mathcal{A}_i) \in \mathcal{T}$ for $1 \leq i \leq k$. Suppose that $(T_i, \mu_i, \mathcal{A}_i)$  satisfies properties E and M for all $i = 1, 2, \dots, k$ and 
\begin{equation*}
\lim_{x \rightarrow \infty} \frac{h (T_{i+1}) \, u_{i+1} (x)}{h (T_i) \, u_i(x) } > 1
\end{equation*}
for $i= 1, 2, \dots, k-1$.
Then, for any $f_1, \dots, f_k \in L^{\infty} (\lambda)$,
\[ \lim_{N \rightarrow \infty} \frac{1}{N} \sum_{n=1}^N \prod_{i=1}^k f_i (T_i^{[u_i(n)]} x) = \prod_{i=1}^k \int f_i \, d \mu_i  \quad \text{in } L^2(\lambda).\]
\end{Theorem}

The following theorem is an immediate consequence of Theorem \ref{main:thm:sec1}, Theorem \ref{thm:BKQW}, and Theorem \ref{thm:pm:hardy}. 

\begin{Theorem}
\label{thm:4.3:hardy:multi:piecewise}
Let $u_1(x), \dots, u_k(x) \in \mathcal{H}$ be subpolynomial functions such that $\lim\limits_{x \rightarrow \infty} \frac{u_i(x)}{x} \geq 1$ for $1 \leq i \leq k$. 
Assume that, for each $1\leq i\leq k$, $u_i(x)$ has the canonical decomposition $u_i(x)=q_i(x)+w_i(x)$, where $w_i(x) =0$ or $x^\epsilon \prec w_i(x)$ for some $\epsilon>0$. 
Suppose  $(T_i, \mu_i, \mathcal{A}_i) \in \mathcal{T}$ for $1 \leq i \leq k$, and each $(T_i, \mu_i, \mathcal{A}_i)$  satisfies properties E and M.  
Assume further that for $i = 1, 2, \dots, k-1$
\begin{equation}
\label{cond:ent:thm:sec4.3}
\lim_{x \rightarrow \infty} \frac{h (T_{i+1}) \, u_{i+1} (x)}{h (T_i) \, u_i(x) } > 1.
\end{equation}
 Let $r_1, \dots, r_k$ be real numbers such that $r_i \geq 2$ for all $i = 1, 2, \dots, k$ and $\sum\limits_{i=1}^k \frac{1}{r_i} \leq \frac{1}{2}$.  
Then for any measurable functions $f_1, \dots, f_k$ satisfying $f_i \in L^{r_i} (\lambda)$,
\[ \lim_{N \rightarrow \infty} \frac{1}{N} \sum_{n=1}^N \prod_{i=1}^k f_i (T_i^{[u_i(n)]} x) = \prod_{i=1}^k \int f_i \, d \mu_i \]
for $\lambda$-almost every $x$.
\end{Theorem}

\begin{Corollary}
Let $(T_i, \mu_i , \mathcal{A}_i) \in \mathcal{T}$ for $1 \leq i \leq k$. Assume that $(T_i, \mu_i, \mathcal{A}_i)$  satisfies properties E and M for any $i = 1, 2, \dots, k$. 
 Let $r_1, \dots, r_k$ be real numbers such that $r_i \geq 2$ for all $i = 1, 2, \dots, k$ and $\sum\limits_{i=1}^k \frac{1}{r_i} \leq \frac{1}{2}$.
\begin{enumerate}[(i)]
\item Let $c \geq 1$. Suppose that $h(T_1)< h(T_2) < \cdots <h(T_k)$.
Then, for any measurable functions $f_1, \dots, f_k$ satisfying $f_i \in L^{r_i} (\lambda)$, we have
\[ \lim_{N \rightarrow \infty} \frac{1}{N} \sum_{n=1}^N \prod_{i=1}^k f_i (T_i^{[n^c]} x) = \prod_{i=1}^k \int f_i \, d \mu_i \]
for $\lambda$-almost every $x$.
\item Let $c_1, \dots, c_k$ be real numbers with $1 \leq c_1 < c_2 < \dots < c_k$.
Then, for any measurable functions $f_1, \dots, f_k$ satisfying $f_i \in L^{r_i} (\lambda)$,
\[ \lim_{N \rightarrow \infty} \frac{1}{N} \sum_{n=1}^N \prod_{i=1}^k f_i (T_i^{[n^{c_i}]} x) = \prod_{i=1}^k \int f_i \, d \mu_i \]
for $\lambda$-almost every $x$.
\end{enumerate}
\end{Corollary}

\subsection{Ergodic averages along primes}
\label{subsec:PM3}

Now we consider ergodic averages along the sequence of primes. In this subsection, $\sum_{p \leq N}$ denotes a sum over primes and $\pi(N)$ denotes the number of primes not exceeding $N$.

We begin by establishing the following equidistribution theorem.
\begin{Theorem}
\label{thm:equi:hardy:prime}
Let $u_1(x), \dots, u_k(x) \in \mathcal{H}$ be subpolynomial functions such that $\lim_{x \rightarrow \infty} \frac{u_i(x)}{x} \geq 1$ for $1 \leq i \leq k$. 
Let $(T_i, \mu_i, \mathcal{A}_i) \in \mathcal{T}$ for $1 \leq i \leq k$. 
Suppose that each $(T_i, \mu_i, \mathcal{A}_i)$ satisfies properties E and M, and 
\begin{equation*}
\lim_{x \rightarrow \infty} \frac{h (T_{i+1}) \, u_{i+1} (x)}{h (T_i) \, u_i(x) } > 1, \quad 1 \leq i \leq k-1.
\end{equation*}
Then, for $\lambda$-almost every $x$, $(T_1^{[u_1(p_n)]} x, \dots, T_k^{[u_k(p_n)]} x)_{n \in \mathbb{N}}$
is equidistributed with respect to $\mu_1 \times \cdots \times \mu_k$.  
\end{Theorem}

\begin{proof}
It is known that for any bounded sequence $(a_n)$, 
\[ \lim_{N \rightarrow \infty} \left| \frac{1}{N} \sum_{n=1}^N \Lambda(n) a_n - \frac{1}{\pi(N)} \sum_{p \leq N} a_p \right| = 0. \]
Therefore, proceeding as in the proof of Theorem \ref{thm:pm:hardy}, it is enough to show that for any $\ell \in \mathbb{N}$ and for any $A_i \in \mathcal{A}_i^{\ell}$, $i = 1, 2, \dots, k$, 
\begin{equation}
\label{thm3.8:eq:a.e.conv} 
\lim_{N \rightarrow \infty} \frac{1}{N} \sum_{n=1}^{N} \Lambda(n) \prod_{i=1}^k 1_{A_i} (T_i^{[u_i(n)]} x) = \prod_{i=1}^k \mu_i(A_i) \quad \text{ for $\lambda$-almost every } x.
\end{equation}
Choose $\delta_0$ small  as in the proof of Theorem \ref{thm:pm:hardy}. 
Expanding the square and using the estimates 
\eqref{thm3.4:estimate:pje1} and \eqref{thm3.4:estimate:pje2}, 
together with $\Lambda(m)\Lambda(n) \leq \log^2 M_2$ for $M_1 \leq m,n < M_2$, we obtain, for 
$M_1 < M_2 \leq (1+\delta_0)M_1$,
\begin{equation}
\int_{0}^1 \left( \sum_{M_1 \leq n < M_2} \Lambda(n) \left( \prod_{i=1}^k 1_{A_i} (T_i^{[u_i(n)]} x) - \prod_{i=1}^k \mu_i(A_i)\right)  \right)^2 \, d \lambda 
 = O ((M_2 -M_1) \log^2 M_2).
\end{equation} 

Now consider 
\[ 
\int_{0}^1 \left( \sum_{M \leq n < N} \Lambda(n) \left( \prod_{i=1}^k 1_{A_i} (T_i^{[u_i(n)]} x) - \prod_{i=1}^k \mu_i(A_i)\right)  \right)^2 \, d \lambda.  \]
We divide the interval $[M, N)$ into subintervals of the form 
\[ [X_0, X_1), [X_1, X_2), \dots, [X_{h-1}, X_h),  \]
where $X_0 = M$, $X_h = N$, $X_{i+1} \leq (1+ \delta_0) X_i$ and $h = O (\log N)$.
Then 
\begin{align*} 
&\int_{0}^1 \left( \sum_{M \leq n < N} \Lambda(n) \left( \prod_{i=1}^k 1_{A_i} (T_i^{[u_i(n)]} x) - \prod_{i=1}^k \mu_i(A_i)\right) \right)^2 \, d \lambda \\ 
&\quad \leq h \cdot \sum_{j=1}^h \int_{0}^1 \left( \sum_{X_{j-1} \leq n < X_j} \Lambda(n) \left( \prod_{i=1}^k 1_{A_i} (T_i^{[u_i(n)]} x) - \prod_{i=1}^k \mu_i(A_i)\right) \right)^2 \, d \lambda  \\ 
&\quad \ll \log N \cdot \left( \sum_{j=1}^{h} (X_{j} - X_{j-1}) \log^2 X_j \right) \leq \log N \cdot \left( \sum_{j=1}^{h} \left(X_{j} \log^2 X_j - X_{j-1} \log^2 X_{j-1} \right) \right)\\ 
&\quad \ll \log N \cdot (N \log^2 N - M \log^2 M) \leq N \log^3 N - M \log^3 M \\ &\quad \ll \sum_{M \leq n < N} \log^3 n. 
\end{align*} 
Note that $\sum\limits_{n=1}^N \log^3 n = O(N \log^3 N)$.
Apply Lemma \ref{Lem:a.e.conv} with 
\[ f_n(x) = \Lambda(n) \prod_{i=1}^k 1_{A_i} (T_i^{[u_i(n)]} x), u_n =  \Lambda(n) \prod_{i=1}^k \mu_i(A_i), \text{ and } v_n = \max \{1, \log^3 n\}. \]
Since $V(N) = O(N \log^3 N)$, the lemma implies that for almost every $x$,
 \begin{equation*}
 \sum_{1 \leq n \leq N} \Lambda(n) \prod_{i=1}^k 1_{A_i} (T_i^{[u_i(n)]} x) = \sum_{1 \leq n \leq N} \Lambda(n) \prod_{i=1}^k \mu_i(A_i) + O \left( (N \log^3 N)^{\frac{1}{2}} (\log (N \log^3 N + 2))^{\frac{2}{3} + \epsilon}  \right).
 \end{equation*}
 Since, by the prime number theorem, $\frac{1}{N} \sum_{n=1}^N \Lambda (n) \rightarrow 1$, we obtain \eqref{thm3.8:eq:a.e.conv}.  
\end{proof}

The following $L^2$-convergence result along the primes is established by invoking the approximation argument used to obtain Theorem \ref{thm:pm:hardy:mean}, together with Theorem \ref{thm:equi:hardy:prime}.
\begin{Theorem}
Let $u_1(x), \dots, u_k(x) \in \mathcal{H}$ be subpolynomial functions such that $\lim_{x \rightarrow \infty} \frac{u_i(x)}{x} \geq 1$ for $1 \leq i \leq k$. 
Let $(T_i, \mu_i, \mathcal{A}_i) \in \mathcal{T}$ for $1 \leq i \leq k$. Suppose that each $(T_i, \mu_i, \mathcal{A}_i)$ satisfies properties E and M, and 
\begin{equation*}
\lim_{x \rightarrow \infty} \frac{h (T_{i+1}) \, u_{i+1} (x)}{h (T_i) \, u_i(x) } > 1 \text{ for } 1 \leq i \leq k-1.
\end{equation*}
Then,  for any $f_1, \dots, f_k \in L^{\infty}(\lambda)$, 
\[ \lim_{N \rightarrow \infty} \frac{1}{ \pi(N)} \sum_{p \leq N} \prod_{i=1}^k f_i (T_i^{[u_i(p)]} x) = \prod_{i=1}^k \int f_i \, d \mu_i  \quad \text{in } L^2(\lambda).\]
\end{Theorem}

 We next turn to almost everywhere convergence. 
The following theorem is an immediate consequence of Theorem \ref{main:thm:sec1}, Theorem \ref{Thm:poly:prime}, and Theorem \ref{thm:equi:hardy:prime}. 
\begin{Theorem}
\label{sec4.4:Cor:main} 
Let $(T_i, \mu_i, \mathcal{A}_i) \in \mathcal{T}$ for $1 \leq i \leq k$. 
Suppose that each $(T_i, \mu_i, \mathcal{A}_i)$  satisfies properties E and M for all $i = 1, 2, \dots, k$.  
Let $q_1(n), \dots, q_k(n) \in \mathbb{Z}[n]$ be polynomials such that $\lim_{n \rightarrow \infty} q_i(n) = \infty$ and 
\[ \lim_{x \rightarrow \infty} \frac{h(T_{i+1}) q_{i+1} (x)}{h(T_i) q_i(x)} > 1 \text{ for } 1 \leq i \leq k-1.\]
 Let $r_1, \dots, r_k$ be real numbers such that $r_i > 1$ for all $i = 1, 2, \dots, k$ and $\sum\limits_{i=1}^k \frac{1}{r_i} < 1$. 
Then, for any measurable functions $f_1, \dots, f_k$ satisfying $f_i \in L^{r_i} (\lambda)$, 
\[ \lim_{N \rightarrow \infty} \frac{1}{ \pi(N)} \sum_{p \leq N} \prod_{i=1}^k f_i (T_i^{q_i(p)} x) = \prod_{i=1}^k \int f_i \, d \mu_i \]
for $\lambda$-almost every $x$.
In particular, if $h(T_i) \ne h(T_j)$ for $i \ne j$, then, for any  measurable functions $f_1, \dots, f_k$ satisfying $f_i \in L^{r_i} (\lambda)$, 
\[ \lim_{N \rightarrow \infty} \frac{1}{ \pi(N)} \sum_{p \leq N} \prod_{i=1}^k f_i (T_i^{p} x) = \prod_{i=1}^k \int f_i \, d \mu_i \]
for $\lambda$-almost every $x$.
\end{Theorem}

The following result, which follows from Theorem 1.1 in \cite{BaDaDoIs}, will be utilized in the proof of Theorem \ref{thm:pm4.3:4.21}.   
\begin{Theorem}[cf. Theorem 1.1 in \cite{BaDaDoIs}]
\label{thm:BaDaDoIs}
Let $(X, \mathcal{B}, \mu, T)$ be a measure-preserving system.
Let $c \in (1, 4/3)$.  Then, for every $f \in L^r(\mu), r>1$, the averages
\[ 
 \frac{1}{\pi(N)} \sum_{p \leq N} f(T^{[p^c]} x) 
 \] 
 converge for $\mu$-almost every $x \in X$.
\end{Theorem}

\begin{Remark}
The original formulation of Theorem 1.1 in \cite{BaDaDoIs} assumes that $T$ is an invertible measure-preserving transformation. The statement of Theorem \ref{thm:BaDaDoIs} follows by passing to the natural extension.
\end{Remark}

We conclude this subsection with the following theorem, whose proof relies on the pointwise convergence results in Theorems \ref{thm:BaDaDoIs} and \ref{Thm:poly:prime}, together with the equidistribution result in Theorem \ref{thm:equi:hardy:prime}.
\begin{Theorem}
\label{thm:pm4.3:4.21}
Let $(T_i, \mu_i , \mathcal{A}_i) \in \mathcal{T}$ for $1 \leq i \leq k$. Assume that $(T_i, \mu_i, \mathcal{A}_i)$  satisfies properties E and M for all $i = 1, 2, \dots, k$.
Let $r_1, \dots, r_k$ be real numbers such that $r_i > 1$ for all $i = 1, 2, \dots, k$ and $\sum\limits_{i=1}^k \frac{1}{r_i} < 1$. 
\begin{enumerate}[(i)]
\item Let $c \in [1, 4/3) $. Suppose that $h(T_1)< h(T_2) < \cdots <h(T_k)$.
Then, for any  measurable functions $f_1, \dots, f_k$ satisfying $f_i \in L^{r_i} (\lambda)$, we have
\[ \lim_{N \rightarrow \infty} \frac{1}{\pi(N)} \sum_{p \leq N} \prod_{i=1}^k f_i (T_i^{[p^c]} x) = \prod_{i=1}^k \int f_i \, d \mu_i \]
for $\lambda$-almost every $x$.
\item Let $c_1, \dots, c_k$ be real numbers with $1 \leq c_1 < c_2 < \dots < c_k$ and $c_i \in (1, 4/3)$ or $c_i \in \mathbb{N}$ for all $i=1, 2, \dots, k$.
Then, for any  measurable functions $f_1, \dots, f_k$ satisfying $f_i \in L^{r_i} (\lambda)$, 
\[ \lim_{N \rightarrow \infty} \frac{1}{\pi(N)} \sum_{p \leq N} \prod_{i=1}^k f_i (T_i^{[p^{c_i}]} x) = \prod_{i=1}^k \int f_i \, d \mu_i \]
for $\lambda$-almost every $x$.
\end{enumerate}
\end{Theorem}
\begin{proof}
Let $c \in (1, 4/3) \cup \mathbb{N}$ and $r>1$. For each $i \in \{1, 2, \dots, k\}$ and for every $f \in L^r (\lambda)$,
\[ \lim_{N \rightarrow \infty} \frac{1}{\pi(N)} \sum_{p \leq N}  f (T_i^{[p^c]} x) = \int f \, d \mu_i \] 
for $\lambda$-almost every $x$.
Indeed, this follows from Theorem \ref{thm:BaDaDoIs} when $c \in (1,4/3)$, and from the result of Mehlhop and S{\l}omian stated in Theorem \ref{Thm:poly:prime} when $a$ is a positive integer. Thus, for every $r>1$, the sequence $\left(T_i^{[p_n^c]}\right)_{n \in \mathbb{N}}$ is pointwise good in $L^r(\lambda)$.

For $(i)$, let $u_i(t)=t^c$ for $1\leq i\leq k$. Since
\[
\frac{h(T_{i+1})u_{i+1}(t)}  {h(T_i)u_i(t)} = \frac{h(T_{i+1})}{h(T_i)}>1
\]
for $1\leq i\leq k-1$, Theorem \ref{thm:equi:hardy:prime} implies that  $(T_1^{[p_n^c]} x, \dots, T_k^{[p_n^c]}x)_{n \in \mathbb{N}}$ is equidistributed with respect to $\mu_1 \times \cdots \times \mu_k$ for $\lambda$-almost every $x$.
So, $(i)$ follows from Theorem \ref{main:thm:sec1}. 

For $(ii)$, let $u_i(t)=t^{c_i}$. Since $c_{i+1}>c_i$,
\[ \frac{h(T_{i+1})u_{i+1}(t)}{h(T_i)u_i(t)} = \frac{h(T_{i+1})}{h(T_i)}t^{c_{i+1}-c_i} \rightarrow\infty \]
as $t\to\infty$. Hence, Theorem \ref{thm:equi:hardy:prime} implies that  $(T_1^{[p_n^{c_1}]} x, \dots, T_k^{[p_n^{c_k}]}x)_{n \in \mathbb{N}}$ is equidistributed with respect to $\mu_1 \times \cdots \times \mu_k$ for $\lambda$-almost every $x$.
Thus, $(ii)$ also follows from Theorem \ref{main:thm:sec1}. 
\end{proof}

\section{sequences of transformations $T_n x = \theta^n x$ with algebraic $\theta > 1$}
\label{sec:beta}
In \cite{Bou3}, Bourgain investigated the sequence $(T_n)_{n \in \mathbb{N}}$ of transformations on the unit interval $X=[0,1]$, defined by
$T_n(x)=\theta^n x \pmod 1,$
and obtained the following result. Note that, in general, the transformations $T_n$ admit invariant probability measures equivalent to the Lebesgue measure $\lambda$, but these invariant measures may depend on $n$.

\begin{Theorem}[Theorem 1.3 in \cite{Bou3}]
\label{Thm:Bourgain:beta}
Let $\theta>1$ be an algebraic number. Then, for any $1$-periodic function $f$ on $\mathbb{R}$ satisfying $\int_0^1 |f|^2 \, d\lambda<\infty$,
\begin{equation}
\frac{1}{N}\sum_{n=1}^N f(\theta^n x)
\longrightarrow
\int_0^1 f \, d\lambda
\end{equation}
for $\lambda$-almost every $x\in\mathbb{R}$.
\end{Theorem}

\begin{Remark}
As Bourgain noted, it is not known whether the assumption that $\theta$ is algebraic is necessary.
\end{Remark}

We also recall the following result on uniform distribution.
\begin{Lemma}[See \cite{KuNi}, Exercise 4.6 in Chapter 1]
\label{lem:Weyl:ud}
Let $\delta>0$, and let $(a_n)$ be a sequence of real numbers such that
$|a_m-a_n|>\delta$ for all $m\ne n$. 
Then the sequence $(a_nx)_{n\in\mathbb{N}}$ is uniformly distributed $\bmod \,1$ for $\lambda$-almost every $x$.
\end{Lemma}

Recall that by Weyl's criterion, the following statements are equivalent:
\begin{enumerate}
\item The sequence $(x_n)_{n\in\mathbb N}$, where $x_n=(x_n^1,\dots,x_n^k)\in\mathbb R^k$, is uniformly distributed in $\mathbb T^k$.
\item For every nonzero $(h_1,\dots,h_k)\in\mathbb{Z}^k$, the sequence
$\left(\sum_{i=1}^k h_i x_n^i\right)_{n\in\mathbb{N}}$
is uniformly distributed $\bmod \,1$.
\end{enumerate}
Therefore, by Lemma \ref{lem:Weyl:ud}, if $\theta_1,\dots,\theta_k$ are distinct real numbers with $\theta_i>1$ for $1\leq i\leq k$, then, for $\lambda$-almost every $x$, the sequence $\left(\theta_1^n x,\dots,\theta_k^n x\right)_{n\in\mathbb{N}}$ is uniformly distributed in $\mathbb{T}^k$.
Combining this observation with Theorem \ref{Thm:Bourgain:beta} and Theorem \ref{main:thm:sec1}, we obtain the following result.

\begin{Theorem}
\label{Thm:Bourgain:algebraic:multiple}
Let $r_1,\dots,r_k$ be real numbers such that $r_i\geq 2$ for $1\leq i\leq k$ and $\sum_{i=1}^k \frac{1}{r_i}\leq\frac{1}{2}.$
Let $\theta_1,\dots,\theta_k$ be distinct algebraic numbers such that $\theta_i>1$ for all $i=1,2,\dots,k$.
Then, for any $1$-periodic measurable functions $f_1,\dots,f_k$ on $\mathbb{R}$ with $\int_0^1 |f_i|^{r_i} d \lambda < \infty$ for $1\leq i\leq k$,
\begin{equation}
\label{eq:5.2}
\lim_{N \rightarrow \infty} \frac{1}{N}\sum_{n=1}^N \prod_{i=1}^k f_i(\theta_i^n x) = \prod_{i=1}^k \int_0^1 f_i \, d\lambda
\end{equation}
for $\lambda$-almost every $x\in\mathbb{R}$.
\end{Theorem}

\begin{proof}
For every $m\in\mathbb{Z}$, Theorem \ref{main:thm:sec1}, together with Theorem \ref{Thm:Bourgain:beta} and the uniform distribution property above, implies that \eqref{eq:5.2} holds for almost every $x\in[m,m+1]$. Since
$\mathbb{R}=\bigcup_{m\in\mathbb{Z}}[m,m+1]$,
it follows that \eqref{eq:5.2} holds for almost every $x\in\mathbb{R}$.
\end{proof}

\section{multiple averages involving $\mathcal{M}^*$ sequences}
\label{sec:marstrand}

In this section, we study multiple ergodic averages associated with $\mathcal M^*$ sequences. We first recall the relevant notions and results.
Let $\mathcal{M}$ be the collection of all $1$-periodic bounded measurable functions on $\mathbb{R}$ and let $\mathcal{L}$ be the collection of all $1$-periodic functions on $\mathbb{R}$ such that $f|_{[0,1]} \in L^1 ([0,1], \lambda)$. 
Note that $\mathcal{M}$ and $\mathcal{L}$ can be identified with $L^{\infty}([0,1], \lambda)$ and $L^1([0,1], \lambda)$, respectively.
For a collection $\mathcal{A}$ of $1$-periodic functions on $\mathbb{R}$, an increasing sequence $(a_n)_{n \in \mathbb{N}}$ of positive integers is called an $\mathcal{A}^*$ sequence if, for every $f\in\mathcal{A}$, the averages
\begin{equation}
\label{eq:mar}
\frac{1}{N}\sum_{n=1}^N f(a_nx)
\end{equation}
converge $\lambda$-almost everywhere.

\begin{Remark}
\label{rem:Raikov}
By Lemma \ref{lem:Weyl:ud}, it follows that for a continuous function $f$, the averages of \eqref{eq:mar}  converge to  $\int_0^1 f \, d \lambda $ for $\lambda$-almost every $x$.  This, together with a standard approximation argument, leads to Raikov's theorem (\cite{Rai}): for every $f\in L^1$, the averages in \eqref{eq:mar} converge to $\int_0^1 f \, d\lambda$ in $L^1$. This, in turn, implies that whenever the averages in \eqref{eq:mar} converge $\lambda$-almost everywhere for some $f\in L^1$, their limit is necessarily $\int_0^1 f \, d\lambda$.
\end{Remark}

Khintchine's strong uniform distribution conjecture asserted that the sequence $a_n=n$ is an $\mathcal{L}^*$ sequence. However, Marstrand disproved this conjecture. Indeed, he showed in \cite{Mar} that the sequences
\[
a_n=n^k \quad (k\in\mathbb{N})
\qquad\text{and}\qquad
a_n=p_n^k \quad (k\in\mathbb{N})
\]
are not $\mathcal{M}^*$ sequences.
On the other hand, Raikov showed that the sequence $a_n=a^n$, where $a\geq 2$ is an integer, is an $\mathcal{L}^*$ sequence, and the following result of Marstrand provided further examples of $\mathcal{M}^*$ sequences. 

\begin{Theorem}[Corollary 6.2 in \cite{Mar}]
\label{thm:Mar:prod}
Let $(a_n)_{n \in \mathbb{N}}$ and $(b_n)_{n \in \mathbb{N}}$ be $\mathcal{M}^*$ sequences, and let $(c_n)_{n \in \mathbb{N}}$ be the increasing enumeration of $\{a_m b_n : m,n\in\mathbb{N}\}$.
Suppose that $a_i b_j=a_k b_l$ implies that $i=k$ and $j=l$.
Then $(c_n)_{n \in \mathbb{N}}$ is an $\mathcal{M}^*$ sequence.
\end{Theorem}

By repeatedly applying Theorem \ref{thm:Mar:prod} together with Raikov's theorem, we obtain the following class of $\mathcal{M}^*$ sequences.
\begin{Corollary} [Corollary 6.3 in \cite{Mar}]
\label{Cor6.3:Mar}
Let $b_1, b_2, \dots, b_k$ be integers such that $b_i \geq 2$ for all $i = 1, 2, \dots, k$ and $(b_i, b_j) =1$ for $i \ne j$.
Let $S = \langle b_1, \dots, b_k \rangle \, (:= \{ \prod\limits_{i=1}^k b_i^{m_i} : m_i \in \mathbb{N} \cup \{0\} \})$ be the subsemigroup of $(\mathbb{N}, \times)$ generated by $b_1, \dots, b_k$.
If $(s_n)_{n \in \mathbb{N}}$ is the increasing enumeration of $S$, then $(s_n)_{n \in \mathbb{N}}$ is an $\mathcal{M}^*$ sequence. 
\end{Corollary}

Indeed, it was pointed out in \cite{Na} that the sequence $(s_n)_{n \in \mathbb{N}}$ in Corollary \ref{Cor6.3:Mar} is an $\mathcal{L}^*$ sequence. 
Moreover, Quas and Wierdl extended Corollary \ref{Cor6.3:Mar} as follows.  
\begin{Theorem}[Theorem 5.7 in \cite{QuWi}]
\label{Thm:QuWi}
Let $(s_n)_{n \in \mathbb{N}}$ be the increasing enumeration of a multiplicative semigroup $S$. Then the following are equivalent.
\begin{enumerate}
\item $S$ is contained in a finitely generated subsemigroup.
\item The sequence $(s_n)_{n \in \mathbb{N}}$ is an $\mathcal{L}^*$ sequence.
\end{enumerate} 
\end{Theorem}

\begin{Remark}
A subsemigroup of a finitely generated semigroup need not itself be finitely generated. For instance, $S_1 = \{ 2^m 3^n : m \geq 1, n \geq 0 \}$ is contained in $S_2 = \{2^m 3^n: m, n \geq 0\} $, but one can easily check that $S_1$ is not finitely generated.
\end{Remark}

The results on the convergence of pointwise ergodic averages along sparse sequences
(Theorems \ref{pointconv:multi:IMNS}, \ref{Thm:poly:prime}, and \ref{thm:BKQW})  provide additional examples of $\mathcal{M}^*$ sequences.
For instance, for an integer $b\geq 2$, the following are known to be
$\mathcal{M}^*$ sequences:
\begin{enumerate}
\item $b^{q(n)}$, where $q(n)$ is a non-constant polynomial with a positive leading coefficient;
\item $b^{q(p_n)}$, where $q(n)$ is a non-constant polynomial with a positive leading coefficient and $(p_n)$ is the sequence of primes in increasing order;
\item $b^{[u(n)]}$, where $u$ is a function belonging to a Hardy field and satisfying the conditions of Theorem \ref{thm:BKQW}.
\end{enumerate}
Moreover, Theorem \ref{thm:Mar:prod} can be applied to these sequences to obtain further examples of $\mathcal{M}^*$ sequences.

We now turn to the corresponding multiple averages associated with $k$-tuples
\[
(a_n^{(1)}x,\dots,a_n^{(k)}x),
\]
where each $(a_n^{(i)})$ is an $\mathcal{M}^*$ sequence. 
For an $\mathcal M^*$ sequence $(a_n)$, the transformations $ x \rightarrow  a_n x \, \bmod 1$ are pointwise ergodic in $L^\infty (\lambda)$, by Remark \ref{rem:Raikov}. Hence, the following result is an immediate consequence of Theorem \ref{main:thm:sec1}.

\begin{Theorem}
\label{Thm:Mar:multi}
For each $1\leq i\leq k$, let $(a_n^{(i)})_{n\in\mathbb{N}}$ be an $\mathcal{M}^*$ sequence.
Suppose that, for $\lambda$-almost every $x$, $(a_n^{(1)}x,\dots, a_n^{(k)}x)_{n\in\mathbb{N}}$ is uniformly distributed in $\mathbb{T}^k$.
Then, for any $1$-periodic bounded measurable functions $f_1,\dots,f_k$,
\[ \lim_{N\rightarrow\infty} \frac{1}{N}\sum_{n=1}^N \prod_{i=1}^k f_i(a_n^{(i)}x) = \prod_{i=1}^k\int_0^1 f_i\,d\lambda \]
for $\lambda$-almost every $x$.
\end{Theorem}

As an application of Theorem \ref{Thm:Mar:multi}, we obtain the following result for increasing enumerations of finitely generated multiplicative semigroups.
\begin{Theorem}
\label{thm:multi:M-applications}
For each $i=1, 2, \dots, k$, let $b_1^{(i)}, \dots, b_{l_i}^{(i)}$ be integers such that
$b_j^{(i)}\geq 2$ and $(b_{j_1}^{(i)}, b_{j_2}^{(i)})=1$ for $j_1\ne j_2$,
and let $(s_n^{(i)})$ be the increasing enumeration of $\langle b_1^{(i)}, \dots, b_{l_i}^{(i)}\rangle$.
Write
\[
K_i=\frac{1}{l_i!}\prod_{j=1}^{l_i}\frac{1}{\log b_j^{(i)}}.
\]
Suppose that the pairs $(l_i,K_i)$, $1\leq i\leq k$, are distinct.
Then, for any $1$-periodic bounded measurable functions $f_1,\dots,f_k$,
\[
\lim_{N\rightarrow\infty}
\frac{1}{N}\sum_{n=1}^N
\prod_{i=1}^k f_i(s_n^{(i)}x)
=
\prod_{i=1}^k\int_0^1 f_i\,d\lambda
\]
for $\lambda$-almost every $x$.
\end{Theorem}

\begin{Remark}
\label{rem:Schanuel}
To the best of our knowledge, it is unknown whether $K_i=K_j$ implies $l_i=l_j$. This question is related to the algebraic independence of logarithms of algebraic numbers. 
This implication holds under Schanuel's conjecture (see, for example, ``Historical note" (p.30-31) in Chapter 3 of \cite{Lang}). Assuming the validity of Schanuel's conjecture, the assumption that the pairs $(l_i,K_i)$, $1\leq i\leq k$, are distinct can be replaced by the condition $K_i\ne K_j$ for $i\ne j$.
\end{Remark}

\begin{proof}[Proof of Theorem \ref{thm:multi:M-applications}]
Let $S_i=\langle a_1^{(i)},\dots,a_{l_i}^{(i)}\rangle$.
It was shown in Lemma 4.1 of \cite{Mar} that
\[
|S_i\cap\{1,2,\dots,n\}|
=
K_i(\log n)^{l_i}+O((\log n)^{l_i-1}).
\]
Thus,
\[
n
=
|S_i\cap\{1,2,\dots,s_n^{(i)}\}|
=
K_i(\log s_n^{(i)})^{l_i}
+O((\log s_n^{(i)})^{l_i-1}).
\]
Hence, for every sufficiently small $\epsilon>0$ and all sufficiently large $n$,
\[
\left(\frac{n}{K_i+\epsilon}\right)^{1/l_i}
\leq
\log s_n^{(i)}
\leq
\left(\frac{n}{K_i-\epsilon}\right)^{1/l_i}.
\]
Since $K_i\ne K_j$ or $l_i\ne l_j$ for $i\ne j$, it follows that
\[
\lim_{n\to\infty}\frac{s_n^{(i)}}{s_n^{(j)}}=0
\quad\text{or}\quad
\infty.
\]
Consequently, for every nonzero $(h_1,\dots,h_k)\in\mathbb{Z}^k$, the sequence $\left(\sum_{i=1}^k h_i s_n^{(i)}\right)_{n\in\mathbb{N}}$ is eventually distinct. Since its terms are integers, Lemma \ref{lem:Weyl:ud} implies that
\[
\left(\sum_{i=1}^k h_i s_n^{(i)}x\right)_{n\in\mathbb{N}}
\]
is uniformly distributed $\bmod\,1$ for $\lambda$-almost every $x$.
By the multidimensional Weyl criterion,
\[
(s_n^{(1)}x,\dots,s_n^{(k)}x)_{n\in\mathbb{N}}
\]
is uniformly distributed in $\mathbb{T}^k$ for $\lambda$-almost every $x$.
The conclusion now follows from Theorem \ref{Thm:Mar:multi}.
\end{proof}

\begin{Remark}
\label{rmk:pair:intro}
Let  $(a_n)_{n \in \mathbb{N}}$ be the increasing enumeration of $\{ 2^l 3^m: l, m \in \mathbb{N} \}$, and let $(b_n)_{n \in \mathbb{N}}$ be the increasing enumeration of $\{ 5^{p} 7^{q}: p, q \in \mathcal{P}\}$.
Arguing as in the proof of Theorem \ref{thm:multi:M-applications}, we conclude that $(a_n x, b_n x)_{n\in\mathbb N}$ is uniformly distributed in $\mathbb{T}^2$ for $\lambda$-almost every $x$.
This, in turn, implies Corollary \ref{cor:ud:rem6.9} in the introductory section.
\end{Remark}

We finish this section with two applications of the preceding results. The first is a direct consequence of the theorem above.
\begin{Corollary}
\label{cor:intro:cite:M*}
Let $b_1, b_2, \dots, b_k$ be integers such that $b_i\geq 2$ for all $i$ and
$(b_i,b_j)=1$ for $i\ne j$.
For each $i=1,2,\dots,k$, let $(s_n^{(i)})_{n\in\mathbb{N}}$ be the increasing enumeration of $\langle b_1, \dots, b_i\rangle$.
Then, for any $1$-periodic bounded measurable functions $f_1,\dots,f_k$,
\[
\lim_{N\rightarrow\infty}
\frac{1}{N}\sum_{n=1}^N
\prod_{i=1}^k f_i(s_n^{(i)}x)
=
\prod_{i=1}^k\int_0^1 f_i\,d\lambda
\]
for $\lambda$-almost every $x$.
\end{Corollary}

A similar argument, together with Theorem \ref{Thm:Bourgain:beta}, leads to the following result. 
\begin{Corollary}
Let $\theta>1$ be an algebraic number, and let $(s_n)_{n\in\mathbb{N}}$ be the increasing enumeration of $\langle b_1, \dots, b_k\rangle$,
where $b_i\geq 2$ for all $i$, $(b_i,b_j)=1$ for $i\ne j$, and $k\geq 2$.
Then, for any $1$-periodic bounded measurable functions $f_1,f_2$,
\[ \lim_{N\rightarrow\infty} \frac{1}{N}\sum_{n=1}^N f_1(s_nx)f_2(\theta^n x) = \int_0^1 f_1\,d\lambda \int_0^1 f_2\,d\lambda \]
for $\lambda$-almost every $x$.
\end{Corollary}

\begin{proof}
By Lemma 4.1 in \cite{Mar}, we have
\[
\log s_n=O(n^{1/k}),
\]
and hence $s_n=o(\theta^n)$ since $k\geq 2$.
By Lemma \ref{lem:Weyl:ud} and the multidimensional Weyl criterion, it follows that
\[
(s_n x,\theta^n x)_{n\in\mathbb{N}}
\]
is uniformly distributed in $\mathbb{T}^2$ for $\lambda$-almost every $x$.
Then the conclusion follows from Theorem \ref{main:thm:sec1}, together with Corollary \ref{Cor6.3:Mar} and Theorem \ref{Thm:Bourgain:beta}. 
\end{proof}

\end{document}